\documentclass[12pt,a4paper,reqno]{amsart}
\usepackage[utf8]{inputenc}
\usepackage{enumerate}
\usepackage{amsfonts, amscd, amsmath, amssymb,epsfig}
\usepackage{hyperref}
\usepackage{stackrel}
\usepackage{graphicx}
\usepackage{subcaption}
\usepackage{color}
\usepackage{xcolor}
\usepackage{comment}
\usepackage{soul}
\usepackage{ulem}
\usepackage{epsfig}
\usepackage{float}
\usepackage{bbm}
\usepackage{dsfont}
\usepackage{relsize}
\usepackage{tikz-cd}
\usepackage{booktabs}   
\usepackage{array}      

\DeclareMathOperator{\pari}{par}

\newcommand{\R}{\mathbb{R}}

\newcommand{\Q}{\mathbb{Q}}
\newcommand{\N}{\mathbb{N}}
\newcommand{\Z}{\mathbb{Z}}
\newcommand{\dr}{{\rm{{d}}}}

\newcommand{\card}[1]{\operatorname{card}(#1)}

\newtheorem{thm}{Theorem}[section]

\newtheorem{lem}[thm]{Lemma}
\newtheorem{prop}[thm]{Proposition}

\newtheorem{rem}[thm]{Remark}

\newcommand{\sign}{\text{sign}}

\newcounter{teoA}

\newtheorem{teoa}[teoA]{Theorem}
\newtheorem{cora}[teoA]{Corollary}

\author[B. Coll, A. Gasull and R.  Prohens]{B. Coll${}^{\dag}$, A. Gasull${}^{\ddag}$ and R. Prohens${}^{\dag}$}
\address{${}^{\dag}{}^{*}$Dept. de Matem\`{a}tiques i Inform\`{a}tica,
IAC3 Institute of Applied Computing \& Community Code \\
Universitat de les Illes Balears \\ 07122 Palma de Mallorca, Illes
Balears, Spain} \email{
tomeu.coll@uib.cat,
rafel.prohens@uib.cat}
\address{${}^{\ddag}$Dept. de Matem\`{a}tiques \\
Universitat Aut\`{o}noma de Barcelona \\ Edifici C, 08193 Cerdanyola del
Vall\`{e}s (Barcelona), Spain.} \email{armengol.gasull@uab.cat}

\subjclass[2020]{Primary 34C07;
	Secondary 34C23, 60C05, 60F05.}
\keywords{Limit cycles; Planar polynomial differential
	systems; Four-monomial systems; Andronov--Hopf bifurcation; Asymptotic density;
	Probabilistic methods.}

\begin{document}
\title[On the abundance of limit cycles]{On the abundance of limit cycles  for simple planar systems}


\begin{abstract}
We show that limit cycles occur frequently among planar polynomial differential systems consisting of four monomials, two in each component of the associated vector field.
More precisely, in the first part of the paper, we represent each system by a vector in $\mathbb{N}^8$ containing the exponents of $x$ and $y$ in its four monomials, independently of their real coefficients. We show that the asymptotic density of systems possessing at least one limit cycle is exactly $1/4$. We also prove that the corresponding asymptotic densities for systems possessing at least two and at least four limit cycles are at least $15/256$ and $1/512$, respectively.

In the second part, we study the abundance of four-monomial differential systems possessing at least one limit cycle when the monomial exponents are fixed and each system is instead represented by its four coefficients, that is, by a vector in $\mathbb{R}^4$.

\end{abstract}

\maketitle

\section{Introduction and main results}
When a planar polynomial differential system with few monomials is chosen at random, regardless of its coefficients, it is natural to ask whether the number of monomials alone provides a quantitative measure of the likelihood that the system has one, two, or more limit cycles.

In \cite[Th.~1.2]{BCG21}, the authors consider, for each $n\in\N$, the following family ${\mathcal{M}}_n$ of polynomial differential equations:
$$
(\dot x,\dot y)=\sum_{j=1}^na_jX_j(x,y),\quad \mbox{with}\quad
X_j(x,y)=
\begin{cases}
(x^{n_j}y^{k_j},0),\quad \mbox{or},\\
(0,x^{n_j}y^{k_j}),
\end{cases}
$$
where $a_j\in\R$ for $j\in\{1,\dots,n\}$, and the pairs $(n_j,k_j)\in\N_0^2$ range over all possible values; here $\N_0=\N\cup\{0\}$.
It is shown there that systems in ${\mathcal{M}}_n$ have no limit cycles for $n\in\{1,2,3\}$. Thus, in our search for simple planar systems with limit cycles, we investigate the abundance of systems with a prescribed number of limit cycles among polynomial differential systems consisting of four monomials.

More precisely, given $m\in\N$ and $n=(n_1,n_2,\dots,n_8)\in\N_0^8$ with all $n_i\le m$, we consider the following two families of four-monomial differential equations:
\begin{equation}\label{eq-1}
\dot x=ax^{n_1}y^{n_2}+bx^{n_3}y^{n_4},\quad
\dot y=cx^{n_5}y^{n_6}+dx^{n_7}y^{n_8},
\end{equation}
and
\begin{equation}\label{eq-3-1}
	\dot x = a x^{n_1} y^{n_2} + b x^{n_3} y^{n_4} + c x^{n_5} y^{n_6}, \qquad
	\dot y = d x^{n_7} y^{n_8},
\end{equation}
where $abcd\neq0$.

We investigate the abundance of systems with a prescribed number of limit cycles in each family as $m\to\infty$. We first give the definitions and results for the more interesting family~\eqref{eq-1}. The definitions for~\eqref{eq-3-1} are analogous.

We formalise the notion of abundance by introducing the asymptotic density of systems with a prescribed minimum number of limit cycles. Roughly speaking, this density measures, as $m$ tends to infinity, the ratio of the number of exponent vectors for which the corresponding family contains a system with at least $k$ limit cycles, for some choice of the coefficients, to the total number of exponent vectors in~\eqref{eq-1}.

For a given $n=(n_1,n_2,\dots,n_8)\in\N_0^8$, we define $\ell(n)\in\N_0\cup\{\infty\}$ as the supremum of the numbers of limit cycles of system~\eqref{eq-1} over all choices of the coefficients $a$, $b$, $c$, and $d$.

For example, since linear systems have no limit cycles, it holds that $\ell(n_1,n_2,\dots,n_8)=0$ whenever $n_1+n_2=1$, $n_3+n_4=1$, $n_5+n_6=1$, and $n_7+n_8=1$. A further example is provided by the family
\begin{equation}\label{eq-5}
\dot x=ax^{n_1}+by^{n_4},\quad
\dot y=cx^{n_1}+dy^{n_4},
\end{equation}
where $n_1$ and $n_4$ are distinct odd natural numbers, $n_1,n_4\ge1$.
It is proved in \cite[Prop.~2.3]{CGP-2023} that there exist coefficients $a$, $b$, $c$, and $d$ for which system~\eqref{eq-5} has at least one hyperbolic limit cycle. Hence, for distinct odd natural numbers $n_1,n_4\ge1$, we have, for system~\eqref{eq-1}, $\ell(n_1,0,0,n_4,n_1,0,0,n_4)\ge1$.

Planar $S$-systems, introduced by Savageau in 1969 in the context of biochemical systems theory, have the form~\eqref{eq-1}, but with real exponents and defined in the first quadrant. They are studied in \cite[Section~7]{BH-19} and \cite{BHMR-19}. For an admissible set of parameter and exponent values, the authors prove the existence of at least three hyperbolic limit cycles entirely contained in the open first quadrant. Building on this work, \cite[Th.~2]{GS-24} establishes that some systems in the family~\eqref{eq-1} have at least 12 limit cycles in the whole plane. This implies that there exist $n\in\N^8_0$ such that $\ell(n)\ge12$.

It is well known that a uniform probability measure cannot be defined on $\N_0^8$, since this set is infinite. To measure the abundance of a subset of $\N_0^8$, we therefore use asymptotic density rather than probability. For instance, the asymptotic density of the subset $\{n\in\N_0^8\, :\, n_1 \,\mbox{even}\}$ should be $1/2.$ 

To define the asymptotic density of systems in the family~\eqref{eq-1} having at least $k$ limit cycles, for each $m\in\N$ we introduce the function ${\mathcal K}$ by
\begin{equation}\label{eq:K}
{\mathcal K}(m,k)=\card{\{n=(n_1,n_2,\dots,n_8)\in\N_0^8\,:\,n_i\le m,\,\ell(n)\ge k \}}.
\end{equation}
 The quotient ${{\mathcal K}(m,k)}/{(m+1)^8}$ gives the relative frequency of exponent vectors associated with systems in the family~\eqref{eq-1} having at least $k$ limit cycles, independently of the coefficients.

We define the asymptotic density of systems having at least $k$ limit cycles in the family~\eqref{eq-1} as
\begin{equation*}
{\mathcal{A}}_k=\liminf_{m\to\infty}\frac{{\mathcal K}(m,k)}{(m+1)^8}.
\end{equation*}
It follows that $0\le{\mathcal{A}}_{k+1}\le {\mathcal{A}}_k$ for all $k$. Moreover, by definition, $\mathcal{A}
	_0=1.$ The main result of this paper is Theorem~\ref{teoa-A}, which gives the exact value of ${\mathcal{A}}_1$ and lower bounds for ${\mathcal{A}}_k$, with $k\in\{2,3,4\}$, for system~\eqref{eq-1}. 
\begin{teoa}\label{teoa-A}
Consider the family of differential systems~\eqref{eq-1}, 
\begin{equation*}
	\dot x=ax^{n_1}y^{n_2}+bx^{n_3}y^{n_4},\quad
	\dot y=cx^{n_5}y^{n_6}+dx^{n_7}y^{n_8}.
\end{equation*}
If ${\mathcal{A}}_k$ denotes the asymptotic density of systems having at least $k$ limit cycles, then
\[
{\mathcal{A}}_1=\frac14, \quad  {\mathcal{A}}_2\ge \frac{15}{256},\quad {\mathcal{A}}_3\ge {\mathcal{A}}_4\ge \frac1{512}.
\]
Moreover, the limit defining ${\mathcal{A}}_1$ exists, and the asymptotic density of exponent vectors for which no choice of the coefficients yields a limit cycle is $3/4$.
\end{teoa}

To obtain these lower bounds, it suffices to estimate the asymptotic density for specific subfamilies of~\eqref{eq-1}. As we will see, the key to proving $\mathcal{A}_1\ge 1/4$ is to show that approximately one quarter of the systems undergo an Andronov--Hopf bifurcation for suitable values of $a,b,c$ and~$d$. The reverse inequality follows from the Bendixson--Dulac criterion and by using that the index of an equilibrium enclosed by a periodic orbit must be one. The proofs of $\mathcal{A}_2\ge 15/256$ and $\mathcal{A}_4\ge 1/512$ use the same idea, together with symmetries arising in certain subfamilies. We also use the immediate inequality $\mathcal{A}_3 \ge \mathcal{A}_4$.

Analogously to ${\mathcal A}_k$, we define the asymptotic density ${\mathcal B}_k$ for systems~\eqref{eq-3-1}. More precisely, let $\mathcal K_B(m,k)$ count the exponent vectors in $\{0,\ldots,m\}^8$ for which some choice of coefficients in~\eqref{eq-3-1} yields at least $k$ limit cycles, and set
\[
\mathcal B_k=\liminf_{m\to\infty}\frac{\mathcal K_B(m,k)}{(m+1)^8}.
\] As shown in the next result, although systems~\eqref{eq-3-1} may admit limit cycles, the asymptotic density of those possessing some limit cycle is zero.

\begin{teoa}\label{prop-B}
Consider the family of differential systems~\eqref{eq-3-1}, 
\begin{equation*}
	\dot x = a x^{n_1} y^{n_2} + b x^{n_3} y^{n_4} + c x^{n_5} y^{n_6}, \qquad
	\dot y = d x^{n_7} y^{n_8}.
\end{equation*}  For every $k>0$, the asymptotic density of systems having at least $k$ limit cycles is ${\mathcal{B}}_k=0$. Moreover,
	\begin{enumerate}[(i)]
		\item If $n_8\ne0$, then the system has no limit cycles.
		\item  If $n_1=n_8=0$, $n_2$, $n_3$, $n_5$, and $n_7$ are odd, $n_4$ and $n_6$ are even, and $(n_2+1)(n_3-n_5)+(n_7+1)(n_4-n_6)\neq0$, then there are systems~\eqref{eq-3-1} with at least one hyperbolic limit cycle.
	\end{enumerate}
\end{teoa}

To prove that ${\mathcal{B}}_k=0$ for $k>0$, and to establish item {\it (i)}, we use classical tools to rule out limit cycles in certain subfamilies, including the Bendixson--Dulac criterion and reversibility arguments. To prove item {\it (ii)}, we perturb a family of Darboux integrable centres within~\eqref{eq-3-1} and study the associated Abelian integral.

To complement our study of the frequency of limit cycles among systems consisting of exactly four monomials, in the second part we investigate how often limit cycles occur when the exponent vector in $\N^8_0$ is fixed and the coefficient vector in $\R^4$ is chosen at random. 

This second question is considerably
more difficult, and we obtain only partial results.

A standard probabilistic framework for quantifying the abundance of differential systems with a limit cycle for fixed exponents is described in \cite{M72,M59} and \cite[Thm.~2.1]{CGM21}. We briefly recall it in the next paragraph.

Multiplying $(a,b,c,d)$ by any $\lambda>0$ merely rescales time and leaves the oriented phase portrait unchanged. Thus, it is natural to assign equal probability to rays in coefficient space emanating from the origin. This procedure associates each ray with a point on the unit sphere in four-dimensional space. As explained in the cited papers, a natural way to assign equal probability to each direction is to take the four coefficients of the system as independent and identically distributed (i.i.d.) standard normal random variables with distribution $\operatorname{N}(0,1)$.

Accordingly, we associate with system~\eqref{eq-1} the random planar system
\begin{equation*}\label{eq-1-random}
	\dot x=Ax^{n_1}y^{n_2}+Bx^{n_3}y^{n_4},\quad
	\dot y=Cx^{n_5}y^{n_6}+Dx^{n_7}y^{n_8},
\end{equation*}
where $A,B,C$, and $D$ are i.i.d. Gaussian random variables with distribution $\operatorname{N}(0,1)$.

 For system~\eqref{eq-1}, when $\Delta_0\ne0$, it is useful to introduce the rational numbers
 \begin{equation}\label{eq:Lambdas}
 \Lambda_1=\frac{\Delta_1}{\Delta_0}\quad \mbox{and} \quad \Lambda_2=\frac{\Delta_2}{\Delta_0},
 \end{equation}
defined as ratios of the following determinants: 
\begin{align}
\Delta_0&=
\begin{vmatrix}
	n_1-n_3 & n_2-n_4\\
	n_5-n_7 & n_6-n_8
\end{vmatrix}, \qquad \Delta_1=
\begin{vmatrix}
n_5-n_7 & n_6-n_8\\
n_3-n_7-1 & n_4-n_8+1
\end{vmatrix}
\label{eq:Deltas}\\
\Delta_2 &=
\begin{vmatrix}
	n_3-n_7-1 & n_4-n_8+1\\
	n_1-n_3 & n_2-n_4
\end{vmatrix}.\label{eq:Deltas2}
\end{align}
Clearly, $\Delta_j\in\Z$ for $j=0,1,2.$

Our main results for system~\eqref{eq-1} with fixed exponents provide two ways to obtain lower bounds for the probability that the system possesses at least one limit cycle. The second approach only works when $\Lambda_1$ and $\Lambda_2$ are  integer numbers.

Naturally, both approaches rely on prior knowledge of the existence of limit cycles for deterministic systems within the corresponding family.

\begin{teoa}\label{prop-1-2}
Consider system~\eqref{eq-1} 
 and suppose that it has at least one limit cycle whenever $(a,b,c,d)\in{\mathcal H}$, for some measurable set ${\mathcal H}\subset\R^4$. Then the probability $p_1$ that it possesses at least one limit cycle is at least
\begin{equation}\label{eq:for1}
\mathbb P\big( (A,B,C,D)\in{\mathcal H}\big)=\frac{1}{4\pi^2} \int_{{\mathcal H}} \operatorname{e}^{-\frac{a^2 + b^2 + c^2 + d^2}{2}}\,\dr a \,\dr b\, \dr c \,\dr d.
\end{equation}
Moreover, suppose $\Delta_0\ne0$ and $\Lambda_1,\Lambda_2\in\Z$, where $\Lambda_1$ and $\Lambda_2$ are defined in~\eqref{eq:Lambdas}. Set
\begin{equation}\label{alpha-gral}
	\alpha=\alpha(a,b,c,d)=(-1)^{\Lambda_1+\Lambda_2}\,a^{\Lambda_1}\,
	b^{1-\Lambda_1}\,c^{\Lambda_2}\,d^{-1-\Lambda_2}.
\end{equation}
Let $\mathcal E_n$ be the set of coefficient vectors $(a,b,c,d)\in(\R\setminus\{0\})^4$ for which system~\eqref{eq-1} has a real equilibrium $(x_0,y_0)$ with $x_0y_0\ne0$. Assume that the normalized system~\eqref{eq:1-bis} has at least one limit cycle for every $\alpha\in(u,v)$, for some $u<v$. Consider the random variable
\begin{equation}\label{eq-K}
	K=(-1)^{\Lambda_1+\Lambda_2}\,A^{\Lambda_1}\,B^{1-\Lambda_1}\,C^{\Lambda_2}\,D^{-1-\Lambda_2},
\end{equation}
where  $A$, $B$, $C$, and $D$  are  i.i.d. $\operatorname{N}(0,1)$ random variables. Then, 
\begin{equation}\label{eq-Prob-K-1}
	p_1\ge\mathbb P\big((A,B,C,D)\in\mathcal E_n,\ u<K<v\big).
\end{equation}
Moreover, if $\mathbb P((A,B,C,D)\in\mathcal E_n\mid u<K<v)=1$ or $\Delta_0$ is odd,
\begin{equation}\label{eq-Prob-K-2}
	p_1\ge \mathbb P\big( u<K<v\big)=F_K(v)-F_K(u),
\end{equation}
where $F_K$ is the distribution function of $K$.
\end{teoa}

\begin{rem}\label{rem:1}
(i)	As we will see in Lemma~\ref{lem:pc} , the assumption in the preceding theorem, restricted to coefficient vectors in $\mathcal E_n$, is equivalent to requiring that the simpler system
	\begin{equation}\label{eq:1-bis}
		\dot x=\alpha\left(x^{n_1}y^{n_2}-x^{n_3}y^{n_4}\right),\quad
		\dot y=x^{n_5}y^{n_6}-x^{n_7}y^{n_8},
	\end{equation}  
	has at least one limit cycle for these values of $\alpha\in(u,v)$. For coefficient vectors outside $\mathcal E_n$, the normalization in Lemma~\ref{lem:pc} is not available.
	
	(ii) In Lemma~\ref{le:equi} we will prove that,  depending on the values of $n_j,$ the set $\mathcal E_n$  can only be one of the following five: 
	\[
	(\R\setminus\{0\})^4, \,\,\, \{ab<0\}, \,\,\,  \{cd<0\},\,\,\,  \{abcd>0\}, \,\,\, \{ab<0\}\cup\{cd<0\}.
	\] 
In particular, when $\Delta_0$ is odd then $\mathcal E_n=(\R\setminus\{0\})^4. $	Its simple structure facilitates the computation of~\eqref{eq-Prob-K-1}. 
\end{rem}

 It is clear from Theorem~\ref{prop-1-2} that, in order to compute lower bounds for the probability that system~\eqref{eq-1}, with fixed exponents, has at least one limit cycle, we must first determine the following objects:
\begin{itemize}
	\item Either a measurable subset $\mathcal{H}$ with the stated properties or an interval $(u,v)$ such that the simpler system~\eqref{eq:1-bis} has at least one limit cycle for every $\alpha\in(u,v)$. In general, determining $\mathcal{H}$ or such an interval is far from straightforward. Indeed, this is a central difficulty related
	to Hilbert’s sixteenth problem.  The examples below illustrate this issue for a couple of particular systems.
	
	\item A tractable expression for the distribution function $F_K$.
\end{itemize}

As a first application, we study the celebrated Higgins--Selkov model ($\nu=2$); see Section~\ref{Higgins-Selkov-model}. It is given by
\begin{equation*}
	\dot x=1-xy^2,\quad
	\dot y=\alpha(xy^2-y).
\end{equation*}
To make this model consistent with our notation (see Remark~\ref{rem:1}), we interchange $x$ and $y$ to obtain the equivalent system
\begin{equation*}
\dot x=\alpha(x^2y-x),	\quad
	\dot y=1-x^2y.
	\end{equation*}
For this system, the authors of \cite{ALV18} conjecture that there is at most one limit cycle and that it exists if and only if $\alpha\in (1,\alpha^*)$, where $\alpha^*\in (1.23,1.24)$. The uniqueness of the limit cycle and the existence of a value $\alpha^*$ with these properties are proved in~\cite{CT19}. It remains to establish that $\alpha^*$ lies in the stated interval. Numerically, we obtain $\alpha^*\approx1.2337$.

 Using these results, Theorem~\ref{prop-1-2}, and Monte Carlo simulations, we find in Section~\ref{Ex:1} that the probability that system 
 \begin{equation}\label{eq-Selkov-random-intro}
 	\dot x=ax^2y+bx,\quad
 	\dot y=c+dx^2y,
 \end{equation}
 has at least one limit cycle yields a Monte Carlo lower-bound estimate of approximately $0.010$.

As a second application, the following corollary identifies a subfamily of system~\eqref{eq-1} for which the distribution function $F_K$ of $K$ has an explicit expression. 

\begin{cora}\label{cor0-fixed-expon}
	Consider system~\eqref{eq-1} with fixed exponents  satisfying $\Lambda_1=-m$ and 
	$\Lambda_2=-m-1,$  $m\in\N,$ where $\Lambda_j, j=1,2,$ are introduced in~\eqref{eq:Lambdas}. Then the random variable $K$ introduced in~\eqref{eq-K} takes the form
	\begin{equation}\label{eq-Z}
		Z=K=-\left(\frac{D}{A}\right)^{m}\,\left(\frac{B}{C}\right)^{m+1},
	\end{equation}

	If the normalized system~\eqref{eq:1-bis} has at least one limit cycle whenever $\alpha\in(u,v)$, for some $u<v$, where $\alpha$ is defined in~\eqref{alpha-gral},
	then the probability that the system has at least one limit cycle satisfies
	\begin{equation*}\label{eq-Prob-1}
		p_1\ge \mathbb P\big((A,B,C,D)\in\mathcal E_n,\ u<Z<v\big).
	\end{equation*}
	If $\mathcal E_n$ contains the event $\{u<Z<v\}$ up to a null set or $\Delta_0$ is odd, 
		\begin{equation*}\label{eq-Prob-2}
		p_1\ge J_m(v)-J_m(u),
	\end{equation*}
where
	\begin{equation*}\label{eq:JiF}
		J_m(x)=\begin{cases}
			F_m\Big(x^\frac1{m(m+1)}\Big),& \mbox{for}\quad x\ge0,\\
			-J_m(-x),& \mbox{for}\quad x<0,
		\end{cases}
	\end{equation*}
	with
	\[
	F_m(t)=\frac{2m}{\pi^2}
	\int_0^\infty
	\frac{s^{m-1}}{1+s^{2m}}
	\arctan\left(
	\frac{t^{m+1}}{s^{m+1}}
	\right)\,\dr s, \quad \mbox{for}\quad t\ge0.
	\]
	Moreover, the functions $F_m$ can be expressed in terms of elementary functions; see Proposition~\ref{prop:quo}.	
\end{cora}

\begin{rem} The conclusion of Corollary~\ref{cor0-fixed-expon} extends to $m=0$ if we set
	$
	J_0(x)=\frac{1}{\pi}\arctan x.$
\end{rem}

The key point in the proof  the preceding corollary is that the additional assumptions on $\Lambda_j$ give $K$ the particular form $Z$  in~\eqref{eq-Z}. It involves only two ratios of pairs of independent $\operatorname{N}(0,1)$ random variables. These ratios are independent $\operatorname{Cauchy}(0,1)$ random variables.

As an application of this corollary we obtain a numerical lower-bound estimate of $0.0053$ for the probability of having at least one limit cycle for system
\begin{equation*}
	\dot x=ax^{2}y^{2}+b,\quad
	\dot y=c+dx^{3}y.
\end{equation*}
This result also relies on the numerical evidence that
\begin{equation*}\label{eq-m-1-n-2}
	\dot x=\alpha\left(x^{2}y^{2}-1\right),\quad
	\dot y=1-x^{3}y,
\end{equation*}
has a limit cycle for $\alpha\in(0.50,0.59)$. The former application and the proof of the corollary are presented in Section~\ref{Ex:2}.

It would also be interesting to study the probability
(or, more precisely, the asymptotic density) that system~\eqref{eq-1} has at least one  limit cycle
when the eight nonnegative integer exponents and the four real parameters are
chosen at random simultaneously. In view of the results of Theorem~\ref{teoa-A}, the next step in this direction would be to obtain the probability $p_1=p_1(n)$ of the
existence of at least one limit cycle for a system, in terms of  the fixed exponents. This problem appears to lie beyond the reach of current techniques.

Each of our three theorems is proved in a separate section. These sections are preceded by Section~\ref{se:prob} containing a review of basic tools from probability theory, together with several new probabilistic results. The paper concludes with Section~\ref{sec-Some-families}, devoted to present examples from the literature of several mathematical models given by planar differential equations with only four monomials. Each model describes a process arising in areas such as electrical engineering, biology, or chemistry, and exhibits limit cycles.

\section{Some preliminary results on probability}\label{se:prob}

In this section, we recall several standard results from probability theory, including the concept of convergence in law and some well-known continuous and discrete distributions. See, for instance, \cite{A60, B95, {JP}} for further details. We also establish several new results that will be crucial in proving our main theorems.

Let $X$ be a random variable and $\{X_m\}_{m\in\N}$ a sequence of random variables, with distribution functions $F(x) = \mathbb P(X \leq x)$ and $F_m(x) = \mathbb P(X_m \leq x)$, respectively. We say that the sequence $\{X_m\}_{m\in\N}$ converges in law to $X$ as $m\to\infty$, and write 
$X_m\overset{{\mathcal L}}{\longrightarrow} X$, if
$\lim_{m\to\infty}F_m(x) = F(x),$ for every $x\in\R$ at which $F$ is continuous. For brevity, we will henceforth denote these limits, as~$m$ tends to infinity, by $F_m(x) \longrightarrow F(x)$.

The following result is Theorem 25.8 of~\cite{B95} and is a simplified version of Portmanteau theorem. It provides alternative characterizations of convergence in law that we will use below.

\begin{thm}[\cite{B95}]\label{theo-Port} 
	Let $X$ and $\{X_m\}_m$ be random variables. The following conditions are equivalent:
	\begin{enumerate}[(i)]
		\item $X_m\overset{{\mathcal L}}{\longrightarrow} X.$
		\item
		$
		{\mathbb{E}}[f(X_m)]\longrightarrow{\mathbb{E}}[f(X)],
		$
		for every real bounded continuous function $f:\R\to\R$.
		\item $\mathbb P(X_m\in A)\longrightarrow\mathbb P(X\in A)$ for every Borel set $A$ such that $\mathbb P(X\in\partial A)=0$.
	\end{enumerate}
\end{thm}

We next recall the distributions used below.

We first introduce the discrete uniform random variable $U_m$, supported on
\begin{equation}\label{eq:T1}
	\mathbb{S}_m:=\left\{ x_k= \frac{k}{m+1}\, : \, k\in\{0,\ldots, m\}\right\},\end{equation} with probability mass function
\[
\mathbb P\Big(U_m=\frac k {m+1}\Big)=\frac1{m+1},\quad k\in \{0,1,\ldots,m\}.
\]
Similarly, the discrete triangular random variable $T_m$ is supported on 
\begin{equation}\label{eq:T0}
	\Q_m:=\left\{ x_k= \frac{k}{m+1}\, : \, k\in\{-m,\ldots, m\}\right\},\end{equation}
and has probability mass function
\begin{equation*}\label{eq:T2}
	\mathbb P\Big(T_m=\frac k {m+1}\Big)=\frac{-|k|+m+1}{(m+1)^2}, \quad k\in \{-m,\ldots,m\}.
\end{equation*}

The standard continuous uniform distribution $U=U(0,1)$ has probability density function $f_U(x)=1$ for $x\in[0,1]$ and $0$ otherwise. Similarly, the standard triangular distribution $T=T(0,1)$ has probability density function
\[
f_T(x)=
\left\{
\begin{array}{ll}
	1+x, & -1\le x\le 0,\\
	1-x, & 0\le x\le 1,\\
	0, & \mbox{otherwise}.
\end{array}
\right.
\]

Other continuous distributions used below include the standard normal distribution $N=N(0,1)$, with density
\[
f_N(x)= \frac1{\sqrt{2\pi}}\operatorname{e}^{-\frac{x^2}{2}}
\]
and the standard Cauchy distribution $Z=\operatorname{Cauchy}(0,1)$, with density
\[
f_Z(x)=\frac{1}{\pi(1+x^2)}.
\] Recall that if \(X\) and \(Y\) are independent standard normal random variables with distribution $N(0,1)$,
then the quotient
\(
Z={X}/{Y}
\)
has the standard Cauchy distribution. We will also use the fact that, by symmetry, $|Z|$ has density
\[
f_{|Z|}(x)=\frac{2}{\pi(1+x^2)}, \quad x>0,
\]
and $0$ otherwise.
The following two results concerning uniform distributions are well known. 
\begin{lem}\label{lem-Y}
	Let $U_m$, $m\ge1$, be discrete uniform random variables.
	Then $U_m\overset{{\mathcal L}}{\longrightarrow}U,$ where $U$ is a standard continuous uniform random variable.
\end{lem}

\begin{lem}
	The difference of two independent standard uniform random variables has the standard triangular distribution.
\end{lem}

The first assertion of the following lemma follows by direct computation, while the second is a consequence of the two preceding lemmas.
\begin{lem}\label{lem-diff-discrete}
	Let $U_m$ and $V_m$ be two independent discrete uniform random variables supported on $\mathbb{S}_m$, see~\eqref{eq:T1}, and define $T_m=U_m-V_m$. Then $T_m$ is a discrete triangular random variable supported on $ \Q_m$. Moreover, $T_m\overset{{\mathcal L}}{\longrightarrow}T$, where $T$ has the standard triangular distribution.
\end{lem}

By the Lemma~\ref{lem-Y}, $U_m\overset{{\mathcal L}}{\longrightarrow}U$. The following lemmas establish an analogous result when $U_m$ is restricted to even values of $k$. These results will be one of the key ingredients in the proof of Theorem~\ref{teoa-A}.  As usual,  $\lfloor x\rfloor$ denotes the floor function, that is, the greatest integer less than or equal to $x$.

\begin{lem}\label{prop-Tme2}
	Let $U_m$ be a discrete uniform random variable, with support  on~ $\mathbb{S}_m,$ see~\eqref{eq:T1}.  Associated to it, let  $U_m^e$  be the normalized discrete random variable defined  on~ $\mathbb{S}_m,$  by
	\[
	q_k:=\mathbb P\Big(U_m^e=\frac k{m+1}\Big)=
	\left\{
	\begin{array}{ll}
		\dfrac{1}{(m+1)\mathcal{S}_m^e} & k \, \mbox{even},\\[0.2cm]
		0 &  k \, \mbox{odd},
	\end{array}\right.
	\]
	where $$\mathcal{S}_m^e=\sum_{0\le 2k \le m} \frac 1{m+1}=\frac{\lfloor m/2\rfloor+1}{m+1}.$$ Then $U_m^e\overset{{\mathcal L}}{\longrightarrow}U$, where $U$ has the standard continuous uniform distribution on $[0,1]$. 
\end{lem}

\begin{proof}

	Observe that, for any continuous function~$g:[0,1]\to\R$,
	\begin{equation}\label{prop-part1}
		{\mathbb{E}}(g(U_m^e))=\sum g(x_k) q_k=\sum  \frac{g(x_{2k})}{(m+1)\mathcal{S}_m^e}= \frac{1}{\mathcal{S}_m^e} \sum \frac{g(x_{2k})}{m+1}.
	\end{equation}
Clearly, $\mathcal{S}_m^e\to1/2$. Notice also that
\[
\frac1{m+1}\sum_{0\le 2k \le m}
g(x_{2k})\longrightarrow \frac12 \int_0^1 g(x)\, \dr x=\frac 12{\mathbb{E}}(g(U)).	\]
Taking limits in~\eqref{prop-part1}, we find
$$
{\mathbb{E}}(g(U_m^e)) \longrightarrow 2 \frac{{\mathbb{E}}(g(U))}{2}={\mathbb{E}}(g(U)).
$$
Hence, by Theorem~\ref{theo-Port},  $U_m^e\overset{{\mathcal L}}{\longrightarrow}U,$ as we wanted to prove.
\end{proof}

In the next lemma, we use conditional distributions and, in particular, the well-known identity
$\mathbb P (A \cap B)= \mathbb P (A \mid B) \mathbb P (B).$

\begin{lem}\label{prop:nova} It holds that $\mathcal{L} (U_m \mid  (m+1)U_m\,\mbox{even})=\mathcal{L} (U^e_m),$ where $U^e_m$ is the discrete random variable introduced in Lemma~\ref{prop-Tme2}. 
\end{lem}	

\begin{proof} To show  that both random variables have the same distribution it suffices to prove that
	$$\mathbb P\Big(U_m=\frac k {m+1} \mid (m+1)U_m \,\mbox{ even}\Big)=\mathbb P\Big(U_m^e=\frac k {m+1}\Big)$$ for every $k\in\{0,\ldots,m\}.$
Indeed, for odd $k$,
\[
\mathbb P\Big(U_m=\frac k {m+1} \mid (m+1)U_m \,\mbox{ even}\Big)=0=\mathbb P\Big(U_m^e=\frac k {m+1}\Big)
\]
whereas, for even $k$,
\begin{multline*}
\mathbb P\Big(U_m=\frac k {m+1} \mid (m+1)U_m \,\mbox{ even}\Big)\\=\frac{\mathbb P\Big(U_m=\frac k {m+1} \Big)}{ \mathbb P \big( (m+1)U_m \,\mbox{ even}\big)}=\frac{1}{(m+1)\mathcal{S}_m^e} =\mathbb P\Big(U_m^e=\frac k {m+1}\Big),
\end{multline*}
by the definition of $U_m^e$ in  Lemma~\ref{prop-Tme2}.
\end{proof}

\begin{rem}\label{rem:Uo} Similarly to $U^e_m,$ we can introduce a new discrete random variable    $U^o_m,$ in this case with support on the values of $\,\mathbb{S}_m$ with $k$ odd. As in Lemma~\ref{prop:nova}, it also holds that
\[
\mathcal{L} (U_m \mid  (m+1)U_m\,\mbox{odd})= \mathcal{L} (U^o_m).
\]
Then, as in Lemma~\ref{prop-Tme2}, $U^o_m\overset{{\mathcal L}}{\longrightarrow}U$,where $U$ has the standard continuous uniform distribution on $[0,1]$.
\end{rem} 

We also need a vector-valued version of the preceding lemma for eight independent discrete uniform random variables and certain events defined by parity constraints. We introduce the corresponding notation before stating the result.

We will write
\[
{\bf U}_m=\big(U_{1,m}, U_{2,m},\ldots, U_{8,m}\big),
\]
where the $U_{j,m}$ are i.i.d. discrete uniform  random variables. It will be also convenient to write ${\bf N}_m=(m+1){\bf U}_m$ and $N_{j,m}=(m+1) U_{j,m}.$ Notice that the random variables $N_{j,m}$ only take integer values between $0$ and~$m.$

Let us introduce the {\it parity events}. For any nonnegative integer number $N,$ define
\[
\pari(N)= \begin{cases} e, & N\quad \mbox{is even},\\ o, & N\quad \mbox{is odd}.\end{cases}
\]
Similarly, if ${\bf N}=(N_1,N_2,\ldots, N_8)\in\N_0^8,$  $\pari({\bf N})$ is the concatenated word $\pari({\bf N})= \pari(N_1)\pari(N_2)\cdots\pari(N_8).$

With this notation, for instance we can write the event
\[E=\{N_{1,m} \mbox{ even}, N_{3,m} \mbox{ odd}, N_{7,m} \mbox{ odd}
\}\]
as
\[E=\{
\pari(N_{1,m})=e, \pari(N_{3,m})=o,\pari(N_{7,m})=o
\}.\]
We use the letter $u$ as a wildcard, meaning that no parity condition is imposed at the corresponding position. The letter $u$ comes from undetermined. For a word $w=w_1\cdots w_8$ with letters in $\{e,o,u\}$, the notation
\[
\{\pari({\bf N}_m)\sim w\}
:=\bigcap_{\{j:\,w_j\ne u\}}
\{\pari(N_{j,m})=w_j\}
\]
denotes the event that all specified parity conditions hold. In particular,
\[E=\{\pari({\bf N}_m)\sim euouuuou\}.\]

Let $\mathcal W=\{e,o,u\}^8$ be the set of words of length eight. For $w\in\mathcal W$, let $\gamma_e(w)$ and $\gamma_o(w)$ denote the numbers of letters $e$ and $o$, respectively, and set $\gamma(w)=\gamma_e(w)+\gamma_o(w)$. We denote the $j$-th letter of $w$ by $w_j$. For example, if $w=euouuuou$, then $\gamma_e(w)=1$, $\gamma_o(w)=2$, $\gamma(w)=3$, and $w_3=o$. 

For each $w\in\mathcal W$, introduce a vector of independent random variables ${\bf U}^w_m=\big(V_{1,m}, V_{2,m},\ldots, V_{8,m}\big),$ where the laws of  $V_{j,m}$   are given by the next rule:
\[
{\mathcal L}(V_{j,m})=\begin{cases} {\mathcal L}( U_{m}^e),  & \mbox{when } w_j= e,\\
	{\mathcal L}(U_{m}^o),  & \mbox{when } w_j= o,\\ {\mathcal L}(U_{m}),  & \mbox{when } w_j= u,
\end{cases}
\]
where $U^e_m$ and $U^o_m$ were introduced in Lemma~\ref{prop-Tme2} and Remark~\ref{rem:Uo}, respectively. 

We are ready to prove the following extension of Lemma~\ref{prop:nova}.

\begin{prop}\label{propo8} Set ${\bf N}_m=(m+1){\bf U}_m.$ For any word $w,$ it holds that $$\mathcal{L} ({\bf U}_m \mid  \pari({\bf N}_m)\sim w)=\mathcal{L} ({\bf U}^w_m).$$ Moreover, ${\bf U}^w_m\overset{{\mathcal L}}{\longrightarrow}{\bf U}$, where ${\bf U}$ has eight independent standard continuous uniform components. 
\end{prop}	

\begin{proof} To prove  that both random variables have the same distribution law it suffices to prove that
	\begin{equation}\label{eq:obj}
		\mathbb P\Big({\bf U}_m=\frac {\bf k} {m+1} \mid \pari({\bf N}_m)\sim w\Big)=\mathbb P\Big({\bf U}^w_m=\frac {\bf k} {m+1}\Big),\end{equation} for every ${\bf k}\in\{0,\ldots,m\}^8.$
	
	Write $N_m=(m+1)U_m$. We use the following parity probabilities:
	\begin{align*}
		\mathbb P\big(\pari(N_m)= e\big)&=\sum_{0\le 2k \le m} \frac 1{m+1}= \frac{\lfloor m/2\rfloor+1}{m+1}= \mathcal{S}_m^e,\\
		\mathbb P\big(\pari(N_m)= o\big)&=\sum_{0\le 2k+1 \le m} \frac 1{m+1}=\frac{\lfloor (m+1)/2\rfloor}{m+1}= \mathcal{S}_m^o.
	\end{align*}

	Let us prove~\eqref{eq:obj}. For any ${\bf k}\in\{0,\ldots,m\}^8,$ such that $\pari({\bf k})_j=w_j,$ for all $j$ such that $w_j\in\{e,o\},$ 
	\begin{align*}
		\mathbb P\Big({\bf U}_m&=\frac {\bf k} {m+1} \mid \pari({\bf N}_m)\sim w\Big)= \mathbb P\Big({\bf N}_m={\bf k}  \mid \pari({\bf N}_m)\sim w\Big)\\&=\frac{ \mathbb P\Big({\bf N}_m=
			{\bf k}, \pari({\bf N}_m)\sim w \Big) }{\mathbb P\Big(\pari({\bf N}_m)\sim w\Big)}=\frac 1{(m+1)^8 (\mathcal S_m^e)^{\gamma_e(w)}  (\mathcal S_m^o)^{\gamma_o(w)}  }\\&= \left(\frac 1{(m+1)\mathcal S_m^e}\right)^{\gamma_e(w)} \left(\frac 1{(m+1)\mathcal S_m^o}\right)^{\gamma_o(w)} \left(\frac 1{(m+1)}\right)^{8-\gamma(w)}\\ &=\mathbb P\Big({\bf U}^w_m=\frac {\bf k} {m+1}\Big).
	\end{align*}	
	
	On the other hand, if   ${\bf k}\in\{0,\ldots,m\}^8$ is such that the above condition does not hold, then 
	\begin{align*}
		\mathbb P\Big({\bf U}_m&=\frac {\bf k} {m+1} \mid \pari({\bf N}_m)\sim w\Big)= \mathbb P\Big({\bf N}_m={\bf k}  \mid \pari({\bf N}_m)\sim w\Big)\\&=\frac{ \mathbb P\Big({\bf N}_m=
			{\bf k}, \pari({\bf N}_m)\sim w \Big) }{\mathbb P\Big(\pari({\bf N}_m)\sim w\Big)}= \frac{ \mathbb P\Big(\varnothing \Big) }{\mathbb P\Big(\pari({\bf N}_m)\sim w\Big)}\\&=0=\mathbb P\Big({\bf U}^w_m=\frac {\bf k} {m+1}\Big).
	\end{align*}	
	
	For each $j$, the law of $V_{j,m}$ is that of $U_m$, $U_m^e$, or $U_m^o$,
	and each of these converges to the standard continuous uniform law.
	Since the coordinates of ${\bf U}^w_m$ are independent for every $m$,
	their joint laws converge to the product of eight standard continuous
	uniform laws. Hence
	${\bf U}^w_m\overset{{\mathcal L}}{\longrightarrow}{\bf U}$,
	which completes the proof. 
\end{proof}

The next result is a key ingredient in the proof of Theorem~\ref{teoa-A}.

\begin{thm}\label{thm:clau} Set ${\bf N}_m=(m+1){\bf U}_m$ and
	\(
	{\bf U}_m=\big(U_{1,m}, U_{2,m},\ldots, U_{8,m}\big),
	\)
	where $U_{j,m}$ are eight i.i.d. uniform discrete random variables. Let $w$ be a word in $\mathcal W.$ Then, if $G:\R^8\to \R$ is a continuous function such that $\mathbb P (G({\bf U})=0)=0,$ where 	${\bf U}=\big(U_{1}, U_{2},\ldots, U_{8}\big),$  and $U_j$  are eight i.i.d. uniform continuous random variables,  then
	\[
	\lim_{m\to\infty} \mathbb P \big(G({\bf U}_m)<0, \pari({\bf N}_m)\sim w\big)= \frac{\mathbb P \big (G({\bf U})<0\big)}{2^{\gamma(w)}}.
	\]
\end{thm}

\begin{proof}
	Let $E_m(w)=\{\pari({\bf N}_m)\sim w\}$. Since the
	coordinates of ${\bf N}_m$ are independent, we have the exact identity
	\[
	\mathbb P(E_m(w))
	=(\mathcal S_m^e)^{\gamma_e(w)}
	(\mathcal S_m^o)^{\gamma_o(w)},
	\]
	where $\mathcal S_m^e$ and $\mathcal S_m^o$ are the even- and
	odd-parity probabilities defined above. In particular,
	\[
	\lim_{m\to\infty}\mathbb P(E_m(w))=2^{-\gamma(w)}.
	\]
	By Proposition~\ref{propo8} and the definition of conditional probability,
	\[
	\begin{aligned}
		&\mathbb P\big(G({\bf U}_m)<0, E_m(w)\big)\\
		&\qquad= \mathbb P\big(G({\bf U}_m)<0 \mid E_m(w)\big)\mathbb P\big(E_m(w)\big)\\
		&\qquad=\mathbb P\big(G({\bf U}_m^w)<0\big)\mathbb P\big(E_m(w)\big).
	\end{aligned}
	\]

	Proposition~\ref{propo8} also implies that
	${\bf U}_m^w\overset{{\mathcal L}}{\longrightarrow}{\bf U}$.
	Since $G$ is continuous and $\mathbb P(G({\bf U})=0)=0$,
	by Theorem~\ref{theo-Port},
	\[
	\lim_{m\to\infty}\mathbb P\big(G({\bf U}_m^w)<0\big)
	=\mathbb P\big(G({\bf U})<0\big).
	\]
	Combining the last three equalities proves the theorem.
\end{proof}

The following proposition explains the value $1/4$ that appears in the proof of $\mathcal{A}_1=1/4$ in Theorem~\ref{teoa-A}. 

\begin{prop} \label{pro:trian}  Let $\mathcal{T}_j$, $j=1,2,3,4$, be continuous i.i.d. random variables with the standard triangular distribution $T$.   Then 
	\[
	\mathbb P\big(\mathcal{T}_{1}\mathcal{T}_{2} (\mathcal{T}_{1}\mathcal{T}_{2}  + \mathcal{T}_{3} \mathcal{T}_{4}) < 0\big)=1/4.
	\]	
\end{prop}

\begin{proof}
	To simplify the calculation, we introduce the random variables $W=\mathcal{T}_1\mathcal{T}_2$ and $V=\mathcal{T}_3\mathcal{T}_4$. In terms of these variables, the probability becomes $\mathbb P(W\left(W+V\right)<0).$
	
	This probability could be computed directly using the corresponding density functions. However, the symmetries of the distributions allow us to avoid these calculations.
	
	The random variables $W$ and $V$ are themselves independent and identically distributed.
	Let $h_{(W,V)}$ denote the joint density of $(W,V)$.
	The density $h_{(W,V)}$ vanishes outside $[-1,1]^2$. Moreover, the symmetry of the standard triangular distribution yields
	\[
	\begin{aligned}
		h_{\left(W,V\right)}(-w,-v)&=h_{\left(W,V\right)}(w,v),\quad h_{\left(W,V\right)}(-w,v)=h_{\left(W,V\right)}(w,v),\\ h_{\left(W,V\right)}(w,-v)&=h_{\left(W,V\right)}(w,v).
	\end{aligned}
	\]
	As a consequence of these symmetries,
	\begin{multline*}
		\mathbb P(W\left(W+V\right)<0)=
		\mathbb P(W>0, W+V<0)
		+
		\mathbb P(W<0, W+V>0)\\
		=2\mathbb P(W>0, W+V<0)=2\iint_Dh_{\left(W,V\right)}(w,v)\,\dr{w}\dr{v}=2\cdot\frac18=\frac14,
	\end{multline*}
	where $D=\{(w,v)\in[-1,1]\times[-1,1]\,:\,w>0,(w+v)<0\}$. Indeed, by symmetry, the lines $w=v$ and $w=-v$, together with the coordinate axes in the $(w,v)$-plane, divide the square $[-1,1]^2$ into eight regions of equal probability.
\end{proof}

We will also use the following result concerning ratios of independent standard normal random variables, which have standard Cauchy distributions. Distribution functions for these ratios and related expressions involving i.i.d. normal random variables are studied, for example, in~\cite{M65,S79}. We focus on random variables of the form $Z=X^mY^{m+1}$, for~$m\in\N_0$.

We need a preliminary lemma.

\begin{lem}\label{le:cond}
	Let $X$ and $Y$ be independent random variables with respective density functions $f_X$ and $f_Y$. Then, for any measurable function $h:\R^2\to\R$ and $u\in\R,$ we have
	\[
	\mathbb P\big( h(X,Y)<u\big) =\int_\R \mathbb P\big( h(X,y)<u\big) f_Y(y)\, \dr y.\]
\end{lem}

\begin{proof} By the continuous law of total probability,
\[
\mathbb P\big( h(X,Y)<u\big) =\int_\R\mathbb P\big( h(X,Y)<u \mid Y=y\big) f_Y(y)\, \dr y.\]
Since $X$ and $Y$ are independent,
\[
P\big( h(X,Y)<u \mid Y=y\big)=P\big( h(X,y)<u\big)
\]
which proves the result.
\end{proof}	

\begin{prop}\label{prop:quo}
	Consider the random variable
	\begin{equation}\label{eq-K-m-m+1}
		Z=-\left(\frac{D}{A}\right)^{m}
		\left(\frac{B}{C}\right)^{m+1},
	\end{equation}
	where $A$, $B$, $C$, and $D$ are independent and identically
	distributed $\operatorname{N}(0,1)$ random variables and $m\in\N$. Then, for $u<v$,
	\begin{equation}\label{eq-Prob-K-m-m+1}
		\mathbb P\bigl(u<Z<v\bigr)= J_m(v)-J_m(u), 	
	\end{equation}
where
	\begin{equation*}
	J_m(x)=\begin{cases}
		F_m\Big(x^\frac1{m(m+1)}\Big),& \mbox{for}\quad x\ge0,\\
	-J_m(-x),& \mbox{for}\quad x<0,
	\end{cases}
	\end{equation*}
with
	\[
	F_m(t)=\frac{2m}{\pi^2}
	\int_0^\infty
	\frac{s^{m-1}}{1+s^{2m}}
	\arctan\left(
	\frac{t^{m+1}}{s^{m+1}}
	\right)\,\dr s, \quad \mbox{for}\quad t\ge0.
	\]
Moreover,
\[
J_m(x)+J_m(1/x)=\begin{cases} 1/2, &\mbox{when}\quad x>0,\\
	-1/2, &\mbox{when}\quad x<0,
	\end{cases}
\]
Furthermore, for $x>0$ and each $m$, the function $\pi J_m(x)$ can be expressed as a sum of $m+1$ terms of the form $\arctan\big(\alpha_j \sqrt[m+1]{x}+\beta_j\big),$   minus $m$ terms of the form  $\arctan\big(\gamma_j \sqrt[m]{x}+\delta_j\big),$ where the constants $\alpha_j,\beta_j,\gamma_j$, and $\delta_j$ can be determined by following the steps of the proof. In particular,
\begin{align*}
J_1(x)&=\frac{1}{\pi}\left(
\arctan(\sqrt2\sqrt x +1)
+\arctan(\sqrt2\sqrt x -1)
-\arctan(x)
\right),\\
J_2(x)&=\frac{1}{\pi}\Big(
\arctan(\sqrt[3]x)
+\arctan(2\sqrt[3]x+\sqrt{3})+\arctan(2\sqrt[3]x-\sqrt{3})\\
&
\quad\quad\,\,\,-\arctan(\sqrt2\sqrt x+1)-\arctan(\sqrt2\sqrt x-1)
\Big),
\end{align*}
and the expression for $J_1$ can also be written more compactly as
\begin{align}\label{eq:j1final}
	J_1(x)=\frac{1}{\pi}\arctan\left(
	\frac{x+\sqrt{2x}}{1+\sqrt{2x}}
	\right),
\end{align}

\end{prop}

\begin{rem} The constants appearing in the expression for $J_m(x)$ in Proposition~\ref{prop:quo} can be written explicitly in terms of trigonometric functions. We have omitted them from the statement because we will only need the case $m=1$.
\end{rem}

\begin{proof}[Proof of Proposition~\ref{prop:quo}]
First, observe that
\[
Z= -\left(\frac{D}{A}\right)^{m}
\left(\frac{B}{C}\right)^{m+1}=\left(\frac{-D}{A}\right)^{m}
\left(\frac{-B}{C}\right)^{m+1}
\]	
Since $A,B,C$, and $D$ are i.i.d. $\operatorname{N}(0,1)$ random variables, $Z$ and $-Z$ have the same distribution.  Moreover, since the ratio of two independent standard normal random variables has the standard $\operatorname{Cauchy}(0,1)$ distribution, we may write $Z=-X^mY^{m+1}$, where $X$ and $Y$ are independent $\operatorname{Cauchy}(0,1)$ random variables. 

 Thus, the sign of \(Z\) is symmetric:
$\mathbb P(Z>0)=\mathbb P(Z<0)=\frac12,$ and it is independent of $T=|X|^m|Y|^{m+1}=|Z|.$ It therefore suffices to study the positive random variable $T$. In particular,
\[
\mathbb P(0<Z<x)
=
\frac12\,
\mathbb P\bigl(|X|^m|Y|^{m+1}<x\bigr)=\frac{\mathbb P(T<x)}2,
\qquad x>0.
\]

Since \(X,Y\sim \operatorname{Cauchy}(0,1)\),  \(|X|\) and $|Y|$ have density
\[
f_{|X|}(x)=f_{|Y|}(x)=\frac{2}{\pi(1+x^2)},\qquad x>0,
\]
and $0$ otherwise. Moreover, their distribution functions are 
\[
\mathbb P(|X|<u)=\mathbb P(|Y|<u)=\frac{2}{\pi}\arctan u,\qquad u\ge0,
\]
and $0$ otherwise.

To calculate $\mathbb P(T<x)$, we apply Lemma~\ref{le:cond} to $h(w,v)=w^mv^{m+1}$ and the independent random variables $|X|$ and $|Y|$. The integrals can be restricted to $(0,\infty)$ because both random variables and $h$ take only nonnegative values. Hence, for $x>0,$
\[
\begin{aligned}
	\mathbb P(T<x)
	&=
	\int_0^\infty
	\mathbb P\left(
	|X|^m t^{m+1}<x
	\right)
	\frac{2}{\pi(1+t^2)}\,\dr t    \\[1mm]
		&=
	\int_0^\infty
	\mathbb P\left(
	|X|<
	\frac{x^{1/m}}{t^{(m+1)/m}}
	\right)
	\frac{2}{\pi(1+t^2)}\,\dr t    \\[1mm]
	&=
	\int_0^\infty
	\frac{2}{\pi}
	\arctan\left(
	\frac{x^{1/m}}{t^{(m+1)/m}}
	\right)
	\frac{2}{\pi(1+t^2)}\,\dr t  \\[1mm]
	&=
	\frac{4m}{\pi^2}
	\int_0^\infty
	\frac{
		s^{m-1}
		\arctan\left(
		\dfrac{x^{1/m}}{s^{m+1}}
		\right)
	}{1+s^{2m}}\,ds=2 J_m(x),
\end{aligned}
\]
where the last integral is obtained by the substitution $t=s^m$. 
Therefore, $\mathbb P(0<Z<x)=J_m(x).$

	Now fix $m\geq1$ and introduce
\[
F_m(t)=J_m\left(t^{m(m+1)}\right),
\qquad t\geq0.
\]
Thus
\[
F_m(t)=\frac{2m}{\pi^2}
\int_0^\infty
\frac{s^{m-1}}{1+s^{2m}}
\arctan\left(
\frac{t^{m+1}}{s^{m+1}}
\right)\,\dr s,
\]
which is the expression for $F_m$ given in the statement.

Next, we determine the distribution function of \(Z\).
\[
	F_{Z}(z)=\begin{cases}
		\mathbb P(Z\le 0)+\mathbb P(0<Z\le z)=
		\frac12+J_m(z),& \mbox{when}  \quad z\ge0,\\
	\mathbb P(Z\le -|z|)
	=
	\mathbb P(Z\ge |z|)
	=
	\frac12-J_m(|z|), & \mbox{when}  \quad z\le0,	
	\end{cases}
\]
Since $J_m(x)=	-J_m(-x)$ for $x<0$, we conclude that $	F_{Z}(z)= \frac12+J_m(z)$ for all $z\in\R$. This establishes~\eqref{eq-Prob-K-m-m+1}.

It remains to obtain an explicit expression for $F_m(t)$, $t>0$, which will yield the corresponding formula for $J_m(x)$ when $x>0$.

To compute $F_m(t)$, first observe that $F_m(0)=0$ and
\begin{align}
F_m'(t)&= \frac{2m}{\pi^2}
\int_0^\infty\frac{\partial}{\partial t} \left(
\frac{s^{m-1}}{1+s^{2m}}
\arctan\left(
\frac{t^{m+1}}{s^{m+1}}
\right)\right)\,\dr s \nonumber\\&\label{eq:Fprima}= 
\frac{2m(m+1)t^m}{\pi^2}
\int_0^\infty
\frac{s^{2m}}
{(1+s^{2m})(s^{2m+2}+t^{2m+2})}\,\dr s.
\end{align}
Differentiation under the integral sign is justified because, for each fixed $t=t_0>0$, there is a neighbourhood $\mathcal{V}_0$ of $t_0$ in which the derivative of the integrand with respect to $t$ is bounded by an integrable function, uniformly for $t\in\mathcal{V}_0$.

The integral giving $F_m'(t)$ can be evaluated using standard techniques for rational functions. Since $F_m(0)=0$, a further integration yields the desired expression for $F_m$.

We give full details for $m=1$. In this case,
\begin{align*}
	F_1'(t)= 
	\frac{4t}{\pi^2}
	\int_0^\infty
	\frac{s^{2}}
	{(1+s^{2})(s^{4}+t^{4})}\,\dr s.
\end{align*}
Using the algebraic identity
\[
\frac{s^2}{(1+s^2)(s^4+t^4)}
=
\frac{1}{1+t^4}
\left(
\frac{s^2+t^4}{s^4+t^4}
-\frac{1}{1+s^2}
\right),
\]
together with the identities
\[
\begin{aligned}
	\int_0^\infty\frac{\dr s}{1+s^2}
	=\frac{\pi}{2},\quad
	\int_0^\infty\frac{s^2\,\dr s}{s^4+t^4}
	=\frac{\pi}{2\sqrt{2} t},\quad
	\int_0^\infty\frac{\dr s}{s^4+t^4}
	=\frac{\pi}{2\sqrt{2}\,t^{3}},
\end{aligned}
\]
we deduce that
\[
F_1'(t)= \frac{ \sqrt2(1+t^2)-2t}{\pi(1+t^4)}.
\]
Using the initial condition $F_1(0)=0$, we obtain 
\[
F_1(t)=\frac{1}{\pi}\left(
\arctan(\sqrt2 t +1)
+\arctan(\sqrt2 t -1)
-\arctan(t^2)
\right)
\]
which gives the first expression for $J_1(x)=F_1(\sqrt x)$ when $x>0$. The second expression, given in~\eqref{eq:j1final}, follows from the first by standard trigonometric identities.

We provide some details for $m=2$ and omit them for general $m$. The key step is again the evaluation of the integral defining $F'_m(t)$.

For $m=2$, formula~\eqref{eq:Fprima} gives
	\[
	F'_2(t)=\frac{12t^2}{\pi^2}
	\int_0^\infty
	\frac{s^4}{(1+s^4)(s^6+t^6)}\,ds.
	\]
	Using the identity
	\[
	\frac{s^4}{(1+s^4)(s^6+t^6)}=
		\frac{1}{1+t^{12}}
		\left(
		\frac{s^4+t^6s^2+t^{12}}{s^6+t^6}
		-\frac{s^2+t^6}{1+s^4}
		\right),
	\]
	and that
	\[
	\begin{aligned}
		\int_0^\infty\frac{ds}{s^6+t^6}
		&=\frac{\pi}{3t^5},\quad
		\int_0^\infty\frac{s^2\,ds}{s^6+t^6}
		=\frac{\pi}{6t^3},\quad
		\int_0^\infty\frac{s^4\,ds}{s^6+t^6}
		=\frac{\pi}{3t},\\
		\int_0^\infty\frac{ds}{1+s^4}
		&=\int_0^\infty\frac{s^2\,ds}{1+s^4}
		=\frac{\pi}{2\sqrt{2}},
	\end{aligned}
	\]
	we deduce that
	\[
	\begin{aligned}
		F'_2(t)
		&=\frac{12t^2}{\pi(1+t^{12})}
		\left(
		\frac{1}{3t}
		+\frac{t^3}{6}
		+\frac{t^7}{3}
		-\frac{1+t^6}{2\sqrt{2}}
		\right)\\
		&=\frac{1}{\pi}
		\frac{4t+2t^5+4t^9
			-3\sqrt{2}(t^2+t^8)}
		{1+t^{12}}.
	\end{aligned}
	\]
Integrating the preceding expression, we obtain
	\[
	\begin{aligned}
		F_2(t)&=\frac1\pi\Big(
		\arctan(t^2)
		+\arctan(2t^2+\sqrt{3})\\
		&\quad+\arctan(2t^2-\sqrt{3})
		-\arctan(\sqrt{2}t^3+1)-\arctan(\sqrt{2}t^3-1)\Big).
	\end{aligned}
	\]
Replacing $t$ by $\sqrt[6]{x}$ gives the desired expression for $J_2(x)$.

Finally, we show that, for every $x>0$ and every $m$,
\[
J_m(x)+J_m(1/x)=1/2.
\]
We use the following integral representation: \[
J_m(x)=\frac{2m}{\pi^2}
\int_0^\infty
\frac{s^{m-1}}{1+s^{2m}}
\arctan\left(\frac{x^{1/m}}{s^{m+1}}\right)\,\dr s,
\qquad x\geq 0.
\]
Making the substitution $s=1/u$, we obtain
\begin{align*}
	J_m(1/x)&=\frac{2m}{\pi^2}
	\int_0^\infty
	\frac{s^{m-1}}{1+s^{2m}}
	\arctan\left(
	\frac{1}{x^{1/m}s^{m+1}}
	\right)\,\dr s\\&=\frac{2m}{\pi^2}
	\int_0^\infty
	\frac{u^{m-1}}{1+u^{2m}}
	\arctan\left(
	\frac{u^{m+1}}{x^{1/m}}
	\right)\,\dr u.
\end{align*}
Consequently, using the identity
\[
\arctan(w)+\arctan(1/w)={\pi}/{2},
\qquad w>0,
\]
we obtain
\begin{multline*}
	J_m(x)+J_m(1/x)\\
	=\frac{2m}{\pi^2}
	\int_0^\infty
	\frac{t^{m-1}}{1+t^{2m}}
	\left[
	\arctan\left(
	\frac{x^{1/m}}{t^{m+1}}
	\right)
	+\arctan\left(
	\frac{t^{m+1}}{x^{1/m}}
	\right)
	\right]\dr t\\
	= \frac{1}{\pi}
	\int_0^\infty	\frac{m t^{m-1}}{1+t^{2m}}\,\dr t=\frac{1}{\pi}
	\int_0^\infty\frac{\dr z}{1+z^2}
	=\frac12,
\end{multline*}
as required.
\end{proof}

\section{Proof of Theorem~\ref{teoa-A}}

We divide this section into two subsections: the first is devoted to proving that
$\mathcal{A}_1=1/4$, while the second studies $\mathcal{A}_k$, for
$k\in\{2,3,4\}$. The proof for $\mathcal{A}_1$ is simpler because it does not require conditioning on the parity of the exponents.

As we will see, to prove the lower bounds it suffices   to restrict our attention to the following subfamily of~\eqref{eq-1}, given by system
	\begin{equation}\label{eq:1-bis2}
		\dot x=\beta\left(x^{n_1}y^{n_2}-x^{n_3}y^{n_4}\right),\quad
		\dot y=x^{n_5}y^{n_6}-x^{n_7}y^{n_8},
	\end{equation}
	where here $\beta$ is a real parameter. It has always an equilibrium at $(1,1).$

\subsection{The study of $\mathcal{A}_{\mathbf 1}$}\label{sec-ThA-proof-1}  
Let us denote by $X_\beta$ the vector field associated with system~\eqref{eq:1-bis2}. 
To establish the existence of a limit cycle surrounding  $(1,1)$ under suitable assumptions, we construct a small-amplitude limit cycle near this point through an Andronov--Hopf bifurcation.

Such a small-amplitude limit cycle can be obtained by making $(1,1)$ a weak focus of order one and then suitably varying the divergence of $X_\beta$ at the equilibrium. See \cite{BL84} for further details.

At the equilibrium, the divergence and the determinant of the Jacobian matrix of system~\eqref{eq:1-bis2} are
\begin{equation*}
\begin{aligned}
\operatorname{div}(X_\beta)&=\beta(n_1-n_3)+n_6-n_8,\\ \det(X_\beta)&=\beta\left((n_1-n_3)(n_6-n_8)+(n_2-n_4)(n_7-n_5)\right)=\beta \Delta_0,
\end{aligned}
\end{equation*}
respectively. To obtain a small-amplitude limit cycle, we first impose 
\begin{equation}\label{eq-T-D}
\operatorname{div}(X_\beta)=0,\quad \det(X_\beta)>0.
\end{equation}
In the generic case $n_1\neq n_3$, we can choose $\beta$ as
$$
\beta=-(n_6-n_8)/(n_1-n_3)+\varepsilon,
$$
where $\varepsilon\in\R$. Then $L_1=\operatorname{div}(X_\beta)=\varepsilon(n_1-n_3)=0$ if and only if $\varepsilon=0$.
When $\operatorname{div}(X_\beta)=0$, conditions~\eqref{eq-T-D} reduce to
\begin{equation}\label{eq-Det}
(n_1-n_3)(n_6-n_8)\Delta_0=(n_1-n_3)(n_6-n_8)\begin{vmatrix}
	n_1-n_3 & n_2-n_4\\
	n_5-n_7 & n_6-n_8
\end{vmatrix} <0.
\end{equation} 

Thus, for $\varepsilon\neq0$, the first Lyapunov quantity at $(1,1)$ is $L_1=\varepsilon(n_1-n_3)\neq0$, whereas for $\varepsilon=0$, the stability of the weak focus at $(1,1)$ is determined by the sign of the second Lyapunov quantity $L_2.$  

The calculation of $L_2$ is rather involved because the weak focus is not at the origin and the linear part of the associated vector field is not in canonical form. 
To determine it, we use an approach suggested by our colleague J. Torregrosa, which slightly modifies the classical procedure for computing Lyapunov constants. This approach is described in detail in~\cite[Prop.~2.4]{CGP-2023}. In the present setting, we apply it to system~\eqref{eq:1-bis2} after translating the equilibrium  $(1,1)$ to the origin, obtaining
\[
\left\{
\begin{array}{ll}
	\dot x=&-(n_6 -n_8)x -\frac{(n_6 -n_8) (n_2 -n_4)} {n_1-n_3}y+{\mathcal{O}}\left(\|(x,y)\|^2\right),\\
	\dot y=&
	(n_5 -n_7) x +(n_6 -n_8)y+{\mathcal{O}}\left(\|(x,y)\|^2\right).
\end{array}
\right.
\]
We construct
a formal Lyapunov function of the form
$$H(x,y)=\sum_{k\ge2} H_k(x,y),$$  and whose quadratic term is
$$
H_2(x,y)=
\frac12(n_5-n_7)x^2+(n_6-n_8)xy+\frac{(n_6-n_8)(n_2-n_4)}{2(n_1-n_3)}y^2.
$$
The polynomials $H_k$ are homogeneous  of degree $k$ and are to be determined appropriately. By condition~\eqref{eq-Det}, $H_2$ is a definite quadratic form whose sign is determined by $\sign(n_5-n_7)$.

We omit the detailed calculations and state the result. We obtain that the sign of the second Lyapunov quantity $L_2$ coincides with the sign of
\begin{equation}\label{eq:L2}
\mathcal{L}_2=\sign(w)\frac{J z^{2} \left(u z -v w \right)}{\left(8 u^{2}+6 v^{2}\right) z^{2}+4 u v w z +6 u^{2} w^{2}},
\end{equation}
where
\[J=\left(\left(r v +s w \right) u +r v \left(r -w \right)\right) z -s u w \left(s +v \right),
\]
and
\[
\begin{array}{lll}
u=n_1-n_3,&v=n_2-n_4,&w=n_5-n_7,\\
z=n_6-n_8,&r=n_3-n_7-1,&s=n_4-n_8+1
\end{array}
\]
are the abbreviations used in this formula.

In the generic case, the parameters can be chosen so that $L_2\neq0$. Therefore, under the conditions
\begin{equation*}
L_1L_2<0\quad\mbox{and}\quad |L_1|\ll|L_2|,
\end{equation*}
a sufficiently small value of $\varepsilon$ produces a small-amplitude limit cycle surrounding the equilibrium  $(1,1)$.

In fact, we do not need the explicit expression for $L_2$; we only need to know that it is generically nonzero. 

We are now ready to derive a lower bound for the asymptotic density of systems in the subfamily~\eqref{eq:1-bis2} satisfying condition~\eqref{eq-Det} and possessing at least one limit cycle.

Given $m\in\N$, for the subfamily~\eqref{eq:1-bis2} of systems such that $n_i\in\N_0$, $n_i\le m$, $i\in\{1,\dots,8\}$, the quotient $\frac{{\mathcal K}(m,k)}{(m+1)^8},$ where ${\mathcal K}(m,k)$ is introduced in~\eqref{eq:K}, represents the relative frequency of systems in this subfamily having at least $k$ limit cycles, regardless of the coefficients. Moreover, we may regard the eight exponents $n_i$, $i\in\{1,\dots,8\}$, as realisations of eight independent discrete uniform random variables $N_{i,m}:=(m+1)U_{i,m}$, where each  $U_{i,m}$ has the same distribution as the random variable $U_m$ introduced after the statement of Theorem~\ref{theo-Port}.

Next, we introduce three auxiliary random variables $R_m, P_m$, and $Q_m$, associated with the conditions $(n_1-n_3)(n_6-n_8)\Delta_0<0,$ $n_1-n_3\ne0$ and $\mathcal{L}_2\ne0,$ respectively.  If $T_{i,m}$, $i=1,2,3,4$, are the discrete, triangular, independent and identically distributed (i.i.d.) random variables defined by
\begin{equation}\label{eq:tt}
\begin{aligned}
	T_{1.m}& =U_{1,m}-U_{3,m},\quad &  	T_{2.m}& =U_{6,m}-U_{8,m}, \\
		T_{3.m}& =U_{2,m}-U_{4,m},\quad &  	T_{4,m}& =U_{7,m}-U_{5,m}, 
\end{aligned}
\end{equation}
the first two are given by:
\[
R_m=T_{1,m}T_{2,m} (T_{1,m}T_{2,m} + T_{3,m} T_{4,m}), \quad P_m=T_{1,m}=U_{1,m}-U_{3,m}.
\]
Define $Q_m$ as the absolute value of the product of the polynomial numerator and denominator in~\eqref{eq:L2}, after replacing each $n_i$ by $N_{i,m}=(m+1)U_{i,m}$ and omitting the factor $\operatorname{sgn}(w)$.

Notice that when we replace $n_i$ by $N_{i,m}=(m+1)U_{i,m}$ in condition~\eqref{eq-Det} and in $n_1-n_3\ne0$, the homogeneity of both expressions allows us to cancel the factors {$(m+1)^4$ and $m+1$, respectively, in the resulting expressions for $R_m$ and~$P_m$.

By the preceding results, the quotient $\frac{{\mathcal K}(m,1)}{(m+1)^8}$ is bounded below by the probability
\begin{equation*}
\mathbb P\big(R_m< 0, P_m\ne0, Q_m\ne0\big).
\end{equation*}

The variable $(m+1)P_m$ and the expression inside the absolute value defining $Q_m$ are evaluations of non identically zero polynomials in the eight independent, uniformly sampled integers $N_{i,m}$.  The standard grid bound for the zeros of a nonzero polynomial of fixed degree gives that both $\mathbb P(P_m=0)$ and $\mathbb P(Q_m=0)$ are of order $O((m+1)^{-1})$. Hence
\begin{equation}\label{eq:zero}
\lim_{m\to\infty} \mathbb P(P_m=0)=0 \quad \mbox{and} \quad \lim_{m\to\infty} \mathbb P(Q_m=0)=0.
\end{equation}
Let us prove that
\begin{equation}\label{eq:simp}
\lim_{m\to\infty} \mathbb P\big (R_m< 0, P_m\ne0, Q_m\ne0\big)=\lim_{m\to\infty} \mathbb P(R_m< 0).
\end{equation}

Indeed,
\begin{multline*}
\{R_m< 0\} = \{R_m< 0, P_m\ne0, Q_m\ne0\} \\ \cup \{R_m< 0, P_m\ne0, Q_m=0\} \cup \{R_m< 0, P_m=0\}
\end{multline*}
where the three sets on the right-hand side are disjoint.
Moreover, $\{R_m< 0, P_m\ne0, Q_m=0\}\subset \{Q_m=0\}$ and $\{R_m< 0, P_m=0\}=\emptyset.$ Hence, $ \mathbb P\big(R_m< 0, P_m=0\big)=0,$ and by~\eqref{eq:zero},
\[
\lim_{m\to\infty} \mathbb P\big(R_m< 0, P_m\ne0, Q_m=0\big)=0.
\]
Therefore, the equality~\eqref{eq:simp} follows.

Consequently, the proof of Theorem~\ref{teoa-A} for at least one limit cycle reduces to evaluating the limit of this probability as $m\to\infty$, since
\[
\mathcal{A}_1 \ge  \lim_{m\to\infty} \mathbb P(R_m< 0)=\lim_{m\to\infty} \mathbb P(T_{1,m}T_{2,m} (T_{1,m}T_{2,m} + T_{3,m} T_{4,m}) <0).
\]

By Lemma~\ref{lem-diff-discrete},  $T_{i,m}\overset{{\mathcal L}}{\longrightarrow} \mathcal{T}_i$, for each $i\in\{1,2,3,4\}$, where the $\mathcal{T}_i$ are i.i.d.  with the standard triangular distribution. The independence of the four coordinates yields joint convergence in law. Since the polynomial defining the inequality is nonzero and the limiting law has a density, its zero set has probability zero. Thus, by Theorem~\ref{theo-Port}(iii),
\begin{multline*}
\lim_{m\to\infty}\mathbb P\big(T_{1,m}T_{2,m} (T_{1,m}T_{2,m}  + T_{3,m} T_{4,m}) < 0\big)\\= \mathbb P\big(\mathcal{T}_{1}\mathcal{T}_{2} (\mathcal{T}_{1}\mathcal{T}_{2}  + \mathcal{T}_{3} \mathcal{T}_{4}) < 0\big)=1/4,
\end{multline*}
where the final equality follows from Proposition~\ref{pro:trian}.

Thus, $\mathcal{A}_1 \ge 1/4$. It remains to prove the reverse inequality.

We claim that, if $n_1n_3n_6n_8uz\Delta_0\ne0$, then condition~\eqref{eq-Det}, that also can be written as $uz\Delta_0<0,$ is also necessary for system~\eqref{eq-1} to have a limit cycle, for any choice of its coefficients.
Indeed, since $n_1n_3n_6n_8\ne0$, both coordinate axes are invariant and every periodic orbit lies entirely in one of the four open quadrants. By reflecting the coordinates, if necessary, which only changes the signs of some coefficients, we can assume that the periodic orbit lies in the first quadrant. Write $(P,Q)$ for the vector field of system~\eqref{eq-1} in these coordinates, keeping the notation $a,b,c,d$ for its coefficients. We can also assume that $abcd\ne0$, since otherwise one of the coordinates is either strictly monotone or constant along the trajectories in this quadrant, ruling out periodic orbits.

Any periodic orbit must enclose an equilibrium. In the first quadrant the equilibrium equations are
\[
x^uy^v=-b/a,\qquad x^wy^z=-d/c.
\]
Taking logarithms, these equations become a linear system in $\log x$ and $\log y$ with determinant $\Delta_0=uz-vw\ne0$. Hence there is at most one equilibrium in the first quadrant. If $(x_0,y_0)$ is this equilibrium, then
\[
\det D(P,Q)(x_0,y_0)=ac\,x_0^{n_1+n_5-1}y_0^{n_2+n_6-1}\Delta_0.
\]
Since the equilibrium enclosed by the periodic orbit is non-degenerate and has index $+1$, it follows that $ac\Delta_0>0$.

On the other hand, taking the Dulac function $B(x,y)=x^{-n_3}y^{-n_8}$, defined in the first quadrant, we obtain
\[
\operatorname{div}(BP,BQ)=au\,x^{u-1}y^{n_2-n_8}
+cz\,x^{n_5-n_3}y^{z-1}.
\]
By the Bendixson--Dulac criterion, the existence of a periodic orbit implies that this divergence must change sign. As a consequence, $au$ and $cz$ have opposite signs, that is, $acuz<0$. Multiplying the inequalities $ac\Delta_0>0$ and $acuz<0$, we get $uz\Delta_0<0$, which proves the claim.

By the same grid bound used above, at most $O((m+1)^7)$ exponent vectors in $\{0,\ldots,m\}^8$ satisfy $n_1n_3n_6n_8uz\Delta_0=0$. Therefore, the claim implies that
\[
\frac{{\mathcal K}(m,1)}{(m+1)^8}
\le \mathbb P(R_m<0)+O((m+1)^{-1}).
\]
Together with the lower bound already proved and using that $\mathbb P(R_m<0)$ tends to  $1/4,$ this yields
\[
\lim_{m\to\infty}\frac{{\mathcal K}(m,1)}{(m+1)^8}=\frac14,
\]
and hence
\[
\lim_{m\to\infty}\frac{\card{\{n\in\{0,\ldots,m\}^8:\ell(n)=0\}}}{(m+1)^8}=\frac34.
\]
This completes the proof of the first part of Theorem~\ref{teoa-A}.

\subsection{The study of $\mathcal{A}_{\mathbf k}$ for $\mathbf {k=2,3,4}$ } 
Following the approach of Subsection~\ref{sec-ThA-proof-1}, we focus on system~\eqref{eq:1-bis2}. We consider several subfamilies  with one or two reflection symmetries or reversibilities with respect to the coordinate axes. Then, for each $m\in\N$, we obtain lower bounds for the relative frequency $\frac{{\mathcal K}(m,k)}{(m+1)^8}$ of systems in these subfamilies exhibiting at least $k$ limit cycles, for $k\in\{2,4\}$. We then use an argument similar to that of Section~\ref{sec-ThA-proof-1}, together with Theorem~\ref{thm:clau}, to obtain lower bounds for the corresponding limits as $m\to\infty$.  For $k=3$, we simply use the inequality $\mathcal{A}_3\ge \mathcal{A}_4$.

We begin by deriving the lower bound for $\mathcal{A}_2$. In system~\eqref{eq:1-bis2}, for each $m\in\N$ and $n_i\in\{0,\dots,m\}$, we consider the subfamily (F2) for which condition~\eqref{eq-Det} holds and the exponents satisfy one of the following four parity conditions:
\[
\begin{array}{lll}
	\text{(F2a)} & n_2,n_4\text{ are even},\quad &n_6,n_8\text{ are odd},\\
	\text{(F2b)} & n_2,n_4\text{ are odd},\quad &n_6,n_8\text{ are even},\\
	\text{(F2c)} & n_1,n_3\text{ are odd},\quad &n_5,n_7\text{ are even},\\
	\text{(F2d)} & n_1,n_3\text{ are even},\quad &n_5,n_7\text{ are odd}.
\end{array}
\]
The subfamily (F2a) is invariant under the symmetry $(x,y)\mapsto(x,-y)$, whereas (F2b) is reversible under $(x,y,t)\mapsto(x,-y,-t)$. Consequently, a small-amplitude limit cycle around $(1,1)$ produces another small-amplitude limit cycle around $(1,-1)$ in either case. In the reversible case the two cycles have opposite stability; in both cases the system has at least two limit cycles.

The subfamilies (F2c) and (F2d) have analogous properties under reflection in $x=0$.

Therefore, for each $m\in\N$, the relative frequency $\frac{{\mathcal K}(m,2)}{(m+1)^8}$ is bounded below by the probability that a system in the subfamily~(F2) has a limit cycle around $(1,1)$.

Notice that for instance the subfamilies  (F2a) and (F2b) are disjoint, and also the  subfamilies (F2c) and (F2d). Other pairs  are not disjoint.

We will follow the results and notation of Theorem~\ref{thm:clau}. In particular, as   in the preceding section, we regard the exponents $n_i$, $i\in\{1,\dots,8\}$, as realisations of eight independent random variables $N_{i,m}=(m+1)U_{i,m}$, each with the distribution of the discrete uniform random variable $U_m$. 

We also use the random variables $T_{j,m}$,  $R_m$, $P_m$, and $Q_m$ introduced in~\eqref{eq:tt}. For this proof, we write $R_m$ as

\begin{align*}
	R_m=T_{1,m}T_{2,m}(T_{1,m}T_{2,m}+T_{3,m}T_{4,m})= G\big({\bf U}_m \big),
\end{align*}
where $$G({\bf x})= (x_1-x_3)(x_6-x_8)\big((x_1-x_3)(x_6-x_8)+(x_2-x_4)(x_7-x_5)\big),$$ 

 ${\bf x}=(x_1,x_2,x_3,x_4,x_5,x_6,x_7,x_8)$ and recall that $${\bf U}_m=\big(U_{1,m}, U_{2,m}, U_{3,m}, U_{4,m}, U_{5,m}, U_{6,m}, U_{7,m}, U_{8,m}\big).$$
\[
\begin{aligned}
	T_{1.m}& =(U_{1,m}-U_{3,m}),\quad &  	T_{2.m}& =(U_{6,m}-U_{8,m}), \\
	T_{3.m}& =(U_{2,m}-U_{4,m}),\quad &  	T_{4,m}& =(U_{7,m}-U_{5,m}), 
\end{aligned}
\]

We also use the independent discrete triangular random variables $T_{j,m}$ introduced in~\eqref{eq:tt}.

For notational convenience  we also introduce the events
\begin{align*}
	&E=\{G ({\mathbf U}_m)<0\}, & A=\{\pari({\bf N}_m)=ueueuouo\},\\
	& B=\{\pari({\bf N}_m)=uououeue\},  & C=\{\pari({\bf N}_m)=ououeueu\},\\
	& D=\{\pari({\bf N}_m)=eueuouou\}.  & 
\end{align*}

With them we know that
\begin{align*}
\mathcal{A_2}&\ge \lim_{m\to\infty}\mathbb P\Big(E\cap(A\cup B\cup C\cup D\big)\cap \{P_m\ne0\} \cap \{Q_m\ne0\} \Big)\\ &= \lim_{m\to\infty}\mathbb P\Big(E\cap(A\cup B\cup C\cup D\big)\Big),
\end{align*}
since the probabilities of the complementaries of the excluded algebraic events tend to zero, as in the proof for $\mathcal{A}_1$.

To compute this last probability, since $A\cap B=C\cap D=\varnothing$, using the inclusion-exclusion
principle, we obtain the identity
\begin{multline*}
	\mathbb P\bigl(E\cap(A\cup B\cup C\cup D)\bigr)=\mathbb P(E\cap A)+\mathbb P(E\cap B)+\mathbb P(E\cap C)+\mathbb P(E\cap D)\\
	-\mathbb P(E\cap A\cap C)-\mathbb P(E\cap A\cap D)-\mathbb P(E\cap B\cap C)-\mathbb P(E\cap B\cap D).
\end{multline*}

Passing to the limit as $m\to\infty$, applying
Theorem~\ref{thm:clau} to each of the four events
and their pairwise intersections, and finally using
Proposition~\ref{pro:trian}, we obtain
\[
\mathcal{A}_2
\ge \left(4\frac{1}{2^4}-4\frac{1}{2^8}\right)
\mathbb P\big(G(\mathbf U)<0\big)
=\frac{15}{64}\mathbb P\big(G(\mathbf U)<0\big)
=\frac{15}{256},
\]
as claimed.

Finally, to obtain a lower bound for the asymptotic density of systems with at least four limit cycles, consider the subfamilies (F4) for which condition~\eqref{eq-Det} holds and the exponents satisfy one of the following parity conditions:
\[
\begin{array}{ll}
	\text{(F4-a)} & n_1,n_3,n_6,n_8\text{ are odd},\quad n_2, n_4,n_5,n_7\text{ are even},\\
	\text{(F4-b)} & n_1,n_3,n_6,n_8\text{ are even},\quad n_2,n_4,n_5,n_7\text{ are odd}.
\end{array}
\]

The first subfamily is invariant under the symmetries
$(x,y)\mapsto(x,-y)$ and $(x,y)\mapsto(-x,y)$, whereas the second
is reversible under $(x,y,t)\mapsto(x,-y,-t)$ and
$(x,y,t)\mapsto(-x,y,-t)$. Consequently, the points $(1,-1)$,
$(-1,1)$, and $(-1,-1)$ are also equilibria. In (F4-a), all four
equilibria have the same stability type; in (F4-b), the equilibria
obtained by a single reflection have reversed stability, whereas
the one obtained by both reflections has the same stability type
as $(1,1)$. Moreover, if a limit cycle surrounds $(1,1)$ and it is in the first quadrant the system will have at least four limit cycles, one surrounding each of the equilibria. 

Therefore, to obtain a lower bound for
$
\lim_{m \to \infty} \frac{\mathcal{K}(m,4)}{(m+1)^8},
$
it suffices to obtain a lower bound for the probability that a system in (F4) has a limit cycle around $(1,1).$ Arguing as in the study of $\mathcal{A}_2,$ we obtain
\begin{align*}
\mathcal{A}_4 \ge \lim_{m\to\infty}\Big( &\mathbb P \big(G(U_m)<0, \pari({\bf N}_m)=oeoeeoeo\big)\\ &+\mathbb P \big(G(U_m)<0, \pari({\bf N}_m)=eoeooeoe\big)\Big)\\&=\frac{2}{2^8}\mathbb P(G(U_m)<0)=\frac1{2^9}= \frac 1{512}.
\end{align*}
Notice that the study of this case is much simpler than the preceding one because  $F4$ has only two families  and, moreover, they are disjoint.
This last result concludes the proof.

\section{Proof of Theorem~\ref{prop-B}}

In contrast to systems consisting
of at most three monomials ($abcd=0$), which admit no limit cycles (see \cite[Th.~1.2]{BCG21}), some systems of the form~\eqref{eq-3-1} may have limit cycles. Nevertheless, we will prove that the asymptotic density of systems having at least $k$ limit cycles is ${\mathcal{B}}_k=0$ for every $k>0$.

We start showing that system~\eqref{eq-3-1} has no limit cycles whenever $n_8\ne 0$. 

Under this assumption, the line $y=0$ is
invariant. Hence, any periodic orbit must be
entirely contained in one of the two half-planes
$y>0$ or $y<0$. By the absence of limit cycles for
systems with at most three monomials, we may also assume that $abcd\ne0$.

If $n_7$ is even, then $\dot y$ does not change
sign in either half-plane ($x<0$, $x>0$).
Therefore, the existence of periodic orbits requires $n_7$ to be odd, and we assume this throughout the remainder of the proof.

Observe that, in each of the two half-planes,
$\dot y$ has a constant nonzero sign whenever
$x\ne 0$. Therefore, any periodic orbit must
intersect the line $x=0$ at least twice. Moreover, such
intersections must be transverse, since otherwise
the intersection point would be an equilibrium. Furthermore, such a periodic orbit must surround an equilibrium $(0,y^*)$, with $y^*\ne0$.

We distinguish four cases according to the
number of vanishing exponents in the list
$\mathcal{N}:=[n_1,n_3,n_5]$.

If $n_1n_3n_5\ne 0$, the line $x=0$ is also
invariant. Since periodic orbits cannot intersect
an invariant line, no periodic orbits can exist.

If exactly one of the three exponents in
$\mathcal{N}$ vanishes, there are no equilibria outside $y=0$. Consequently, there are no periodic orbits in this case either.

Assume next that exactly two of the three
exponents in $\mathcal{N}$ vanish, say
$n_3=n_5=0$. Then system \eqref{eq-3-1}
takes the form
\begin{equation*}
	\dot x = a x^{n_1}y^{n_2}
	+ b y^{n_4} + c y^{n_6},
	\qquad
	\dot y = d x^{n_7}y^{n_8},
\end{equation*}
where $n_1\geq 1$ and $n_7$ is odd. 

Consider the Dulac function $B(x,y)=y^{-n_8}$,
which is well defined and smooth in each of the
two half-planes. A direct computation gives
\[
D:=\operatorname{div}(BX)
=a n_1 x^{n_1-1}y^{n_2-n_8},
\]
where $X$ denotes the vector field associated
with the system.

If $n_1$ is odd, then $D$ has a constant sign
and is not identically zero in either half-plane.
Since both half-planes are simply connected,
the classical Bendixson--Dulac criterion implies
that no periodic orbits can exist.

If $n_1$ is even, the system is reversible under
the transformation
\[
(x,y,t)\longmapsto(-x,y,-t).
\]
Indeed, its first component is even in $x$,
whereas its second component is odd in $x$.

As noted above, every periodic orbit must
intersect the symmetry line $x=0$ transversely
at least twice. By reversibility, every such
periodic orbit belongs to a continuous family
of periodic orbits. More precisely, nearby
trajectories starting on $x=0$ also meet this
line transversely, and reversibility forces
them to close. Thus, periodic orbits cannot be
isolated, and hence no limit cycles can exist.

Finally, suppose that all three exponents in
$\mathcal{N}$ vanish. The system becomes
\begin{equation*}
	\dot x = a y^{n_2}
	+ b y^{n_4} + c y^{n_6},
	\qquad
	\dot y = d x^{n_7}y^{n_8}.
\end{equation*}
In this case,
\[
\operatorname{div}(BX)=0,
\qquad B(x,y)=y^{-n_8}.
\]
Thus, $B$ is an integrating factor in each
of the two half-planes.

A smooth first integral can then be easily found in each half-plane.
Consequently, any periodic orbit belongs to
a family of periodic level curves of this first integral
and cannot be isolated. Therefore, this
case cannot give rise to limit cycles either.

We conclude that system \eqref{eq-3-1}
has no limit cycles whenever $n_8\ne 0$. Moreover, in general, the existence of limit cycles would require $n_7$ to be odd.

In summary, if system~\eqref{eq-3-1} has a limit cycle, it must be of the form
\begin{equation*}\label{eq-3-2}
	\dot x = a x^{n_1} y^{n_2} + b x^{n_3} y^{n_4} + c x^{n_5} y^{n_6}, \qquad
	\dot y = d x^{2m_7-1},
\end{equation*}
with $m_7\ge1$. Further restrictions on the six exponents in the first equation can be obtained, but we do not pursue this question here. 

Inspired by this result, to prove part~{\it (ii)}, we consider the following subfamily of~\eqref{eq-3-2}, 
\begin{equation}\label{eq:ham}
	\dot x = a y^{2m_2-1} + \varepsilon\beta x^{n_3} y^{n_4} + \varepsilon \gamma x^{n_5} y^{n_6}, \qquad
	\dot y = d x^{2m_7-1},
\end{equation}
with $m_2,m_7\ge 1,$    $a>0,$  $d<0,$ and $\varepsilon$ a small parameter, and prove that it admits limit cycles.
  This system is  an $\varepsilon$-perturbation of a Hamiltonian system, namely, 
\begin{equation*}
	\dot x = \frac{\partial H(x,y)}{\partial y} + \varepsilon\big(\beta x^{n_3} y^{n_4} + \gamma x^{n_5} y^{n_6}\big), \qquad
	\dot y = -\frac{\partial H(x,y)}{\partial x},
\end{equation*}
where
\begin{equation*}
	H(x,y)=a\frac{y^{2m_2}}{2m_2}-d\frac{x^{2m_7}}{2m_7}.
\end{equation*}
The period annulus of the unperturbed system ($\varepsilon=0$)  consists of the ovals $\gamma(h)\subset\{(x,y)\in\R^2:H(x,y)=h\}$, $h>0$, surrounding the equilibrium $(0,0).$ 
	Using the associated Melnikov--Poincaré--Pontryagin function $M(h)$, we show that a hyperbolic limit cycle bifurcates from this period annulus.

	More precisely, we obtain 
	\begin{equation*}
		M(h)=\iint_{G(h)}\left(\beta n_3x^{n_3-1}y^{n_4}+\gamma n_5x^{n_5-1}y^{n_6}\right)\,\dr x\,\dr y,
	\end{equation*}
	where
	\[
	G(h)=\{(x,y)\in\R^2\,:\,H(x,y)\le h\},
	\]
	for each $h>0$.
	By Pontryagin's theorem \cite{P34}, each simple zero $\bar{h}$ of $M(h)$ gives rise to a hyperbolic limit cycle of system~\eqref{eq:ham} converging to $\gamma(\bar{h})$ as $\varepsilon\to0$. See \cite{CC07,DLA06} for details.
	
	Following \cite[Thm.~2.2]{G21}, define $I_{i,j}=\iint_{
G(1)}x^{i-1}y^j\,\dr x\,\dr y$, for $i\in\N$ and $j\in\N_0$. For the odd values of $i$ and even values of $j$ used below, $I_{i,j}>0$. Using the change of variables $x=\omega^{m_2}X$ and $y=\omega^{m_7}Y$, and taking $h=\omega^{2m_2m_7}$, we have
	\[
	M(h)=\beta n_3\omega^{l}I_{n_3,n_4}+\gamma n_5\omega^{k}I_{n_5,n_6},
	\]
	where $l=m_2n_3+m_7(n_4+1)$ and $k=m_2n_5+m_7(n_6+1).$  Also note that
	\begin{multline*}
		2(l-k)= 2\big(m_2(n_3-n_5)+ m_7(n_4-n_6)\big)\\=(n_2+1)(n_3-n_5)+(n_7+1)(n_4-n_6)\ne0. 
	\end{multline*}
	Hence, under the hypotheses, $M(h)$ is a polynomial
	in $\omega$ given by an arbitrary linear combination
	of two distinct monomials. Therefore, unless
	$M(h)\equiv 0$, it has at most one positive zero, and any such zero is simple. Moreover, the
	coefficients can be chosen so that $M(h)$ has exactly one simple positive zero. Consequently, for sufficiently small $\varepsilon$, system~\eqref{eq:ham} has at least one hyperbolic limit cycle.
	
	To determine~$\mathcal{B}_k$, observe that
	system~\eqref{eq-3-1} has no limit cycles whenever
	$n_8\ne0$. Hence,
	${\mathcal K}_{\mathcal{B}}(m,k)\le (m+1)^7.$ Consequently,
	$$
	0\le{\mathcal{B}}_k\le
	\lim_{m\to\infty}
	\frac{(m+1)^7}{(m+1)^8}=0,
	$$
	which establishes the result.

\section{Proof of Theorem~\ref{prop-1-2}, Corollary~\ref{cor0-fixed-expon}, and applications}

In this section, we prove Theorem~\ref{prop-1-2} and study lower bounds for the probability of having at least one limit cycle in two families of four-monomial differential systems~\eqref{eq-1} with prescribed exponents.

We need several preliminary results. The first gives necessary and sufficient conditions for the existence of an equilibrium off the coordinate axes. The second provides a normal form when such an equilibrium exists.

\begin{lem}\label{le:equi}   Consider a system~\eqref{eq-1}, with $abcd\ne0,$  and  $\Delta_0\ne0,$ where $\Delta_0$  is defined in~\eqref{eq:Deltas}. 	Let $r_1,r_2\in\mathbb F_2^2$ be the reductions
	modulo $2$ of $(n_1-n_3,n_2-n_4)$ and $(n_5-n_7,n_6-n_8)$,
	respectively.
	
	Then  the system has a real  equilibrium  $(x_0, y_0)$ with  $x_0 y_0 \neq 0,$ if and only if
	one of the following mutually
	exclusive conditions holds:
	\begin{enumerate}
		\item[(i)] $\Delta_0$ is odd.
        \item[(ii)]$\Delta_0$ is even and 
	\begin{enumerate}
		\item[(a)] $r_1=(0,0)$, $r_2\ne(0,0)$, and $ab<0$.
		\item[(b)] $r_2=(0,0)$, $r_1\ne(0,0)$, and $cd<0$.
		\item[(c)] $r_1=r_2\ne(0,0)$, and $abcd>0$.
		\item[(d)] $r_1=r_2=(0,0)$, and $ab<0$ and $cd<0$.
	\end{enumerate}
\end{enumerate}
\end{lem}

\begin{proof}
	For convenience, we introduce the following variables
	\[
	u_1=n_1-n_3, \quad v_1=n_2-n_4,\quad
	u_2=n_5-n_7, \quad v_2=n_6-n_8.
	\]
	and the matrix
	\[
	M=\begin{pmatrix}
		u_1&v_1\\
		u_2&v_2
	\end{pmatrix}.
	\]
	Then, $
	\Delta_0= \det(M)=u_1v_2-u_2v_1\ne0.$

	Since $abcd\ne0$ and we are interested only in
	solutions with $xy\ne0$, the equilibrium must satisfy 
	\begin{equation}\label{eq:reduced}
		\begin{cases}
			x^{u_1}y^{v_1}=p,\\
			x^{u_2}y^{v_2}=q,
		\end{cases}
		\qquad
		p=-\frac ba,\quad q=-\frac dc.
	\end{equation}
	
	First, we determine the absolute values of $x$ and
	$y$. Taking absolute values and logarithms gives
	\[
	\begin{pmatrix}
		u_1&v_1\\
		u_2&v_2
	\end{pmatrix}
	\begin{pmatrix}
		\log|x|\\
		\log|y|
	\end{pmatrix}
	=
	\begin{pmatrix}
		\log|p|\\
		\log|q|
	\end{pmatrix}.
	\]
	Since $\Delta_0\ne0$, this linear system has exactly
	one solution.
	Thus, the absolute values of $x$ and $y$ are
	uniquely determined and strictly positive.
	
	It remains to determine their possible signs.
	Write
	\[
	\operatorname{sgn}(x)=(-1)^\alpha,\,\,
	\operatorname{sgn}(y)=(-1)^\beta, \,\,
	\operatorname{sgn}(p)=(-1)^\gamma,\,\,
	\operatorname{sgn}(q)=(-1)^\delta,
	\]
	where $\alpha,\beta,\gamma,\delta\in\mathbb F_2,$ and $\alpha$ and $\beta$ are unknowns.
	
	The sign conditions in \eqref{eq:reduced}
	are equivalent to
	\begin{equation}\label{eq:signs}
		\overline M
		\begin{pmatrix}
			\alpha\\
			\beta
		\end{pmatrix}
		=
		\begin{pmatrix}
			\gamma\\
			\delta
		\end{pmatrix}
		\quad\text{over }\mathbb F_2,
	\end{equation}
	where
	\[
	\overline M=
	\begin{pmatrix}
		u_1&v_1\\
		u_2&v_2
	\end{pmatrix}\pmod 2.
	\]
	
	If $\Delta_0$ is odd, then $\overline M$ is
	invertible over $\mathbb F_2$. Consequently,
	\eqref{eq:signs} has exactly one solution
	for every pair $(\gamma,\delta)$.
	This proves the first assertion.
	
	Suppose now that $\Delta_0$ is even.
	Then $\overline M$ is singular over $\mathbb F_2$.
	We distinguish the possible configurations
	of its rows.
	
	If $r_1=(0,0)$ and $r_2\ne(0,0)$,
	equation \eqref{eq:signs} is solvable if and
	only if $\gamma=0$. Equivalently, $p>0$,
	which is precisely $ab<0$.
	
	Similarly, if $r_2=(0,0)$ and
	$r_1\ne(0,0)$, solvability is equivalent
	to $\delta=0$, or $cd<0$.
	
	If both rows are nonzero, the singularity
	of $\overline M$ implies that $r_1=r_2$,
	because two distinct nonzero vectors in
	$\mathbb F_2^2$ are linearly independent.
	In this case, \eqref{eq:signs} is solvable
	if and only if $\gamma=\delta$.
	This is equivalent to
	$\operatorname{sgn}(p)=\operatorname{sgn}(q),$
	or, equivalently, $abcd>0$.
	
	Finally, if $r_1=r_2=(0,0)$,
	equation \eqref{eq:signs} is solvable if and
	only if $\gamma=\delta=0$, which is
	equivalent to $ab<0$ and $cd<0$.
	
	These cases exhaust all possibilities
	and establish the necessary and sufficient
	conditions.
\end{proof}

In the preceding lemma, if an equilibrium with nonzero coordinates exists, it is not difficult to  determine the total number of equilibria.

\begin{lem}\label{lem:pc}
	Consider a system of the form~\eqref{eq-1} with $abcd\ne0$,
	$\Delta_0\ne0$, and $\Lambda_1,\Lambda_2\in\Z$, where the
	quantities are defined in~\eqref{eq:Lambdas}.
	Suppose the system has a real equilibrium $(x_0,y_0)$ with
	$x_0y_0\ne0$. Then an invertible linear change of coordinates
	and a constant nonzero rescaling of time transform the system into
	\eqref{eq:1-bis}, namely,
	\[
	\dot x=\alpha\left(x^{n_1}y^{n_2}-x^{n_3}y^{n_4}\right),\qquad
	\dot y=x^{n_5}y^{n_6}-x^{n_7}y^{n_8},
	\]
	where
	\begin{equation}\label{eq:alpha-equilibrium}
		\begin{aligned}
			\alpha&=\frac{a}{c}x_0^{n_1-n_5-1}y_0^{n_2-n_6+1}=\frac bd\left(-\frac ab\right)^{\Lambda_1}
			\left(-\frac cd\right)^{\Lambda_2}\\
			&=(-1)^{\Lambda_1+\Lambda_2}
			a^{\Lambda_1}b^{1-\Lambda_1}
			c^{\Lambda_2}d^{-1-\Lambda_2},
		\end{aligned}
	\end{equation}
coincides with the expression~\eqref{alpha-gral}.
	In particular, $\alpha$ does not depend on the choice of the
	equilibrium with nonzero coordinates.
\end{lem}

\begin{proof}
	At any such equilibrium, the identities
	\[
	x_0^{n_1-n_3}y_0^{n_2-n_4}=-\frac ba,
	\qquad
	x_0^{n_5-n_7}y_0^{n_6-n_8}=-\frac dc
	\]
	hold. Introduce new coordinates
	$X=x/x_0$, $Y=y/y_0$ and the rescaled time
	$\tau=cx_0^{n_5}y_0^{n_6-1}t$.
	The time-rescaling factor is nonzero; its sign does not affect to
	the existence of periodic orbits. Direct substitution gives
	\[
	\frac{\dr X}{\dr\tau}
	=\alpha\left(X^{n_1}Y^{n_2}-X^{n_3}Y^{n_4}\right),
	\qquad
	\frac{\dr Y}{\dr\tau}
	=X^{n_5}Y^{n_6}-X^{n_7}Y^{n_8},
	\]
	with
	\[
	\alpha=\frac ac x_0^{n_1-n_5-1}y_0^{n_2-n_6+1}
	=\frac bd x_0^{r}y_0^{s},
	\]
	where $r=n_3-n_7-1$ and $s=n_4-n_8+1$.
	By the definitions of $\Lambda_1$ and $\Lambda_2$,
	\[
	(r,s)=-\Lambda_1(n_1-n_3,n_2-n_4)
	-\Lambda_2(n_5-n_7,n_6-n_8).
	\]
	Since both $\Lambda_j$ are integers, the equilibrium identities
	may be raised to these powers without ambiguity, even when the
	bases are negative. Consequently,
	\[
	\begin{aligned}
		\alpha&=\frac bd
		\left(-\frac ba\right)^{-\Lambda_1}
		\left(-\frac dc\right)^{-\Lambda_2}=\frac bd
		\left(-\frac ab\right)^{\Lambda_1}
		\left(-\frac cd\right)^{\Lambda_2},
	\end{aligned}
	\]
	which is equivalent to~\eqref{eq:alpha-equilibrium}.
\end{proof}

\subsection{Proof of Theorem~\ref{prop-1-2}}

Expression~\eqref{eq:for1} follows directly because the coefficients
$(a,b,c,d)$ are realisations of independent and identically
distributed $\mathrm{N}(0,1)$ random variables $A,B,C$,
and $D$, respectively.

We now prove~\eqref{eq-Prob-K-1}. For every coefficient vector
$(a,b,c,d)\in\mathcal E_n$, the system admits a real nonzero
equilibrium, and hence by Lemma~\ref{lem:pc}, it can be transformed  into
system~\eqref{eq:1-bis}. The corresponding parameter $\alpha$ is the real number
$\alpha(a,b,c,d)$ given by~\eqref{alpha-gral}.
Consequently, on the event
\[
\{(A,B,C,D)\in\mathcal E_n,\ u<K<v\},
\]
the normalized system, and therefore the original system,
has at least one limit cycle. This proves~\eqref{eq-Prob-K-1},
\begin{equation*}
	p_1\ge\mathbb P\big((A,B,C,D)\in\mathcal E_n,\ u<K<v\big).
\end{equation*}
If the event $\{u<K<v\}$ is contained in $\mathcal E_n$
up to a null set, then this bound simplifies to~\eqref{eq-Prob-K-2},
\[
p_1\ge \mathbb{P}(u<K<v)=F_K(v)-F_K(u).
\]
By item (i) of Lemma~\ref{le:equi}   the same happens if $\Delta_0$ is odd  because  $\mathcal{E}_n=(\R\setminus\{0\})^4,$ see also Remark~\ref{rem:1}.(ii).

This completes the proof of Theorem~\ref{prop-1-2}.

\subsection{First example}\label{Ex:1}

As explained in the introduction, motivated by the Higgins--Selkov model (see Section~\ref{Higgins-Selkov-model}), we show (assuming that a numerical conjecture holds and using Monte Carlo simulation) that the probability $p_1$ for system~\eqref{eq-Selkov-random-intro},
\begin{equation*}
	\dot x=ax^2y+bx,\quad
	\dot y=c+dx^2y.
\end{equation*}
has a Monte Carlo lower-bound estimate
of approximately  $0.01$. Since $\Delta_0=1$ is odd, by  the second part of Theorem~\ref{prop-1-2}, 
\begin{equation*}
	p_1\ge \mathbb P\left(u<\frac{B^3D}{A^2C^2}<v\right),
\end{equation*}
where $A,B,C$, and $D$ are independent $\operatorname{N}(0,1)$ random variables with realisations $a,b,c$, and $d$, respectively, and $u<v$ are chosen so that the normalized Higgins--Selkov model
\begin{equation*}
	\dot x=\alpha(x^2y-x),	\quad
	\dot y=1-x^2y,
\end{equation*}
has at least one limit cycle. Subject to the numerically supported fact that for $\alpha>\alpha^*>1.23,$ (see \cite{CT19}) this system has no limit cycles, we may take $(u,v)=(1,1.23)$. The lower endpoint is $u=1$ because, at $u=1$, this normalized system undergoes a supercritical Hopf bifurcation at $(1,1)$. This follows, for example, from the expression for $\mathcal{L}_2$ in~\eqref{eq:L2}.

Hence,
\begin{equation*}
	p_1\ge P=\mathbb P\left(1<\frac{B^3D}{A^2C^2}<1.23\right).
\end{equation*}

To estimate this probability, we apply the Monte Carlo method using $10^m$ samples, for $m=5,6,7,8$. Briefly, the Monte Carlo method estimates probabilities by generating a large number of independent random samples.
For a given event, we count the samples satisfying its defining condition.
The probability is approximated by the proportion of successful samples. Further applications can be found in~\cite{CGM21,CGP-2023}. 

Using $10^m$ independent samples of $(A,B,C,D)$ for $m=5,6,7,8$, we obtain the respective estimates: $$0.01005000, \, 0.01028500,\, 0.01021930,\, 0.01017507.$$   Thus, $P\approx 0.0102$,  suggesting $p_1\gtrsim0.01$; the simulation alone does not prove $p_1>0.01$.

\subsection{Proof of Corollary~\ref{cor0-fixed-expon} and second example}\label{Ex:2}

\begin{proof}[Proof of Corollary~\ref{cor0-fixed-expon}]

By the second part of Theorem~\ref{prop-1-2}, the general lower bound is
\begin{equation*}
	p_1\ge \mathbb P\big((A,B,C,D)\in\mathcal E_n,\ u<K<v\big),
\end{equation*}
where $A,B,C$ and $D$ are i.i.d., with distribution $N(0,1),$ and 
\begin{equation*}
	K=Z=-\left(\frac{D}{A}\right)^{m}\,\left(\frac{B}{C}\right)^{m+1},
\end{equation*}
where $D/A$ and $B/C$ are independent standard Cauchy random variables.

 Also by Theorem~\ref{prop-1-2}, if $\mathcal E_n$ contains the event $\{u<Z<v\}$ up to a null set, or $\Delta_0$ is odd,
\begin{equation*}
	p_1\ge \mathbb P(u<Z<v)= F_Z(V)-F_Z(u)=J_m(v)-J_m(u), 	
\end{equation*}
where  the last equality is proved in Proposition~\ref{prop:quo}, and
$J_m$ is defined there. This completes the proof.
\end{proof}

As an application of Corollary~\ref{cor0-fixed-expon} and the preceding results, we show that the probability that the system \begin{equation*}
	\dot x=ax^{2}y^{2}+b,\quad
	\dot y=c+dx^{3}y,
\end{equation*}
 has at least one limit cycle has  numerical lower-bound estimate of $0.0053$.
 
 To apply the corollary, since for the above system $${\bf n}=(2,2,0,0,0,0,3,1),$$ we first check that  $\Delta_0=4$ is even, $\Delta_1=-4$ and $\Delta_2=-8.$  Then $\Lambda_1=-1,$ $\Lambda_2=-2,$ and  $m=1$ in Theorem~\ref{prop-1-2}. Thus,
 \begin{equation*}
 	K=-\left(\frac{D}{A}\right)\,\left(\frac{B}{C}\right)^{2}.
 \end{equation*}
Moreover, in the notation of Lemma~\ref{le:equi}, we have $r_1=(0,0)$ and $r_2=(1,1)$ and, as a consequence, the system is under condition $(ii).(a)$ and
 $\mathcal E_n=\{ab<0\}.$

 Then, we seek two values $(u,v)$ such that the system
 \begin{equation*}
 	\dot x=\alpha\left(x^{2}y^{2}-1\right),\quad
 	\dot y=1-x^{3}y,
 \end{equation*}
 has at least one limit cycle for every $\alpha\in(u,v)$, for some $u<v$. To determine $u$, we use the expression for $\mathcal{L}_2$ in~\eqref{eq:L2}, which is negative in this case when $\alpha=1/2$.  Thus, at this value of $\alpha$, a supercritical Hopf bifurcation occurs and $(1,1)$ is a stable weak focus. In particular $u=1/2.$

Our numerical computations suggest that the stable limit cycle emerging from the Hopf bifurcation near $(1,1)$ at $\alpha=1/2$ persists up to some $\alpha=\alpha^*$, where $0.59<\alpha^*<0.6$. 

Numerically, we obtain $\alpha^*\approx 0.5981$. These computations were performed using an adaptive explicit Runge--Kutta--Fehlberg method.

Conditional on the numerically suggested existence of limit cycles throughout $(0.5,0.59)$, we obtain the following lower bound:
	\begin{align*}
	p_1&\ge \mathbb P\big((A,B,C,D)\in\mathcal E_n,\ 0.5<Z<0.59\big)\\&=\mathbb P\big(AB<0,\ 0.5<Z<0.59\big)=
	P\big(AB<0\big) P\big(0.5<Z<0.59\big)
	\\&=\frac12\big(J_1(0.59)-J_1(0.5)\big),
\end{align*}
The two events are independent, although the random variables $AB$ and $Z$ need not be independent. Indeed, $Z=-(D/A)(B/C)^2$ depends only on $(A,|B|,C,D)$, while conditionally on these variables the sign of $B$ is an independent fair sign. 
Thus $\mathbb P(AB<0\mid A,|B|,C,D)=1/2$ almost surely, giving the required independence and $\mathbb P(AB<0)=1/2$.
Here we have used that the events $\{AB<0\}$ and  $\{0.5<Z<0.59\}$  are independent and that
$$
\mathbb P(AB<0,\, 0.5<Z<0.59)=\frac12\mathbb P(0.5<Z<0.59).
$$

Finally, using the expression for $J_1$ given in~\eqref{eq:j1final},
\begin{multline*}
\frac12\mathbb P(0.5<Z<0.59)=\frac12\big(J_1(0.59)-J_1(0.5)\big)
\\=\frac{1}{2\pi}\left[\arctan\left(\frac{59}{18}-\frac{41\sqrt{118}}{180}\right)-\arctan\left(\frac34\right)\right]
\approx 0.00531,
\end{multline*}
and, as a consequence, from the numerical assumption on the existence of a limit cycle for $\alpha\in(0.5,0.59)$, we get $p_1 \ge 0.0053$.

\section{Some families with four monomials}\label{sec-Some-families}
In this section, we present several planar differential equations models. Each model consists of only four monomials, describes a process arising in areas such as electrical engineering, biology, or chemistry, and exhibits limit cycles.  The first five examples correspond to systems of the form~\eqref{eq-1}; the sixth belongs to the family~\eqref{eq-3-1}.

\subsection{Higgins--Selkov model}\label{Higgins-Selkov-model} 
In 1964, Higgins~\cite{Hig} introduced a simple mathematical model to describe
glycolysis. A few years later, Selkov~\cite{Sel} extended it by proposing an
explicit family of planar differential systems. In dimensionless form, the
model reads
\begin{equation*}
	\dot x = 1 - x y^{\nu}, \qquad
	\dot y = \alpha\,(x y^{\nu} - y),
\end{equation*}
where $\alpha, \nu \in \mathbb{R}$ with $\nu > 1$. Only the first quadrant
is meaningful for the model. Many authors have studied this system for fixed
values of $\nu \in \mathbb{N}$; see, for instance,~\cite{LP} and the
references therein. For certain parameter values, it is known that the
system either has no limit cycles or has a unique limit cycle surrounding the
equilibrium point $(1,1)$; see~\cite{CLT21,CT19}.

\subsection{Oscillations in three-reaction quadratic mass-action models} 
In \cite{BBH}, the authors characterise all two-species, three-reaction, bi\-mo\-lecular-sourced networks that
admit an Andronov--Hopf bifurcation with mass-action kinetics. These include two families of networks
that admit a supercritical Andronov--Hopf bifurcation, and hence, for suitable rate constants, a linearly stable limit cycle. Any such network necessarily has a target complex of molecularity at least four, and there are exactly four such networks whose maximal target molecularity is four.

One example given in \cite{BBH} is the network
\[
2X \xrightarrow{\kappa_1} 3X + Y, \qquad
X + Y \xrightarrow{\kappa_2} Y, \qquad
Y \xrightarrow{\kappa_3} 0,
\]
whose associated mass-action system, where $x$ and $y$ denote the
concentrations of $X$ and $Y$, is the planar four-monomial quadratic system
\[
\begin{aligned}
\dot{x} &= \kappa_1 x^2 - \kappa_2 x y,\\
\dot{y} &= \kappa_1 x^2 - \kappa_3 y.
\end{aligned}
\]
This system undergoes a supercritical Andronov--Hopf bifurcation as the rate
constants vary, and therefore admits a linearly stable limit cycle for
suitable values of $\kappa_1,\kappa_2,\kappa_3$.

\subsection{Generalized two-dimensional Lotka--Volterra schemes}
Simple nonlinear dynamical models exhibiting periodic solutions play an important role in the study of complex dissipative systems, particularly in chemistry \cite{EH1978,FB1985} and biology \cite{W1980}. A classic example is the Lotka--Volterra model, which is widely used to describe oscillatory behaviour in both chemical and biological contexts.

In \cite{DFFS1991}, the authors analyse a two-dimensional generalized Lotka--Volterra model for the following chemical reaction scheme:
\[
\overset{X}{\longrightarrow} X,\quad X\overset{Y}{\longrightarrow} Y, \quad
Y\longrightarrow
\]
given by the kinetic equations
\[
\dot{x} = k_1 x^{r} - k_2 x^p y^q, \quad
\dot{y} = k_3 x^py^q - k_4 y^{s},
\]
where $k_i>0$, $i=1,\dots,4$, and $p,q,r,s$ are real numbers.
A condition for a supercritical Hopf bifurcation is established in~\cite{DFFS1991}. If $k_2=k_3$  and $p=q=r=s= 1$, the model takes the classical Lotka--Volterra system form. Other relevant chemical models also arise as special cases in \cite{EH1978,FB1985,W1980}. Since it is reasonable to assume that all exponents are at least $1$, the proposed kinetic equations are of Kolmogorov type, although some of Kolmogorov's assumptions are not satisfied. The model is also related to nonlinear chemical and biological processes, such as the oscillatory Belousov--Zhabotinsky reaction.

\subsection{A stability problem}
At a conference on the stability of dynamical systems held in Florence in
1985, A.~Bacciotti proposed the problem of determining the stability of the
origin of the planar system
\begin{equation}\label{eq:Bacciotti}
  \dot{x} = x^{2k+1} - y^{2k+1}, \qquad
  \dot{y} = -y + m\,x^{4k+1},
\end{equation}
with $k=1$ and $m\in\mathbb{R}$ a parameter.
Two years later, Galeotti and Gori~\cite{GalGor} proved that, for $k=1$, that
system~\eqref{eq:Bacciotti} has at most one limit cycle, and that such a
cycle exists for some values of~$m$. The hyperbolicity of this limit cycle
was later established in~\cite{GGG}. More generally, Caubergh~\cite{Cau}
showed that, for every $k\geq 1$, there is an open interval of values of~$m$
for which system~\eqref{eq:Bacciotti} has a limit cycle. These limit cycles
arise either from a degenerate Andronov--Hopf bifurcation or from the
breaking of a heteroclinic polycycle.

\subsection{A generalization of linear systems}
Consider the family
\begin{equation}\label{eq:family}
  \dot{x} = a x^{2k+1} + b y, \qquad
  \dot{y} = c x^{2k+1} + d y,
\end{equation}
where $a,b,c,d\in\mathbb{R}$ and $k\in\N_0$. This family extends the
homogeneous linear systems, which correspond to $k=0$, to nonlinear systems
in a particularly simple way. The existence and uniqueness of limit cycles
of~\eqref{eq:family} are completely characterised in~\cite{CGP-2023,HLZ} for $k\ge1$.

More concretely, for $k\geq 1$, system~\eqref{eq:family} has at most one limit cycle, and,
when it exists, it is hyperbolic. Moreover, the limit cycle exists if and
only if $ad-bc>0$ and $ad<0$; it is stable if $d>0$ and unstable if $d<0$.

\subsection{Liénard equation}
One of the earliest models exhibiting a limit cycle in the physics literature
is due to Rayleigh (1877)~\cite{R1877}. In 1926, the Dutch physicist
B.~van der Pol~\cite{vdP1926} described self-sustained oscillations in an
electrical circuit by means of the equation
\[
  \ddot{x} + \varepsilon\,(x^{2}-1)\,\dot{x} + x = 0,
\]
where $\varepsilon>0$ is a parameter. Equivalently, it can be written as the
cubic planar system
\begin{equation}\label{eq-van-der-Pol}
  \dot{x} = y, \qquad
  \dot{y} = -x - \varepsilon\,(x^{2}-1)\,y,
\end{equation}
where $x$ represents the normalised current and $y=\dot{x}$ is
proportional to the voltage across the inductor. In 1928, A.~Li\'enard~\cite{L1928} proved the existence and uniqueness of
a periodic solution for the class of equations
$\ddot{x} + f(x)\,\dot{x} + x = 0$ satisfying suitable conditions on
$F(x)=\int_0^x f(s)\,ds$, a class that includes the van der Pol equation. More recently, Gasull and Giacomini
\cite[Prop.~3.1]{GG02} considered the four-monomial Li\'enard system
\begin{equation}\label{eq-Lienard}
  \dot{x} = y - a x^{2n+1} - x^{2k+1}, \qquad
  \dot{y} = -x,
\end{equation}
with $a\in\mathbb{R}$, $k,n\in\N$ and $k>n$, and proved that it has a limit
cycle if and only if $a<0$; in that case, the limit cycle is unique,
hyperbolic and stable.

\section*{Acknowledgements}
We thank Prof. Maria Jolis for fruitful discussions and valuable suggestions during the preparation of this work.

The first and third authors were partially supported by project PID\-2023-151974NB-I00, funded by the Spanish Ministerio de Ciencia, Innovación y Universidades (MICIU/AEI/10.13039/501100011033/FEDER, EU). The second author was partially supported by
the Ministerio de Ciencia e Innovaci\'{o}n, grant PID2025-168432NB-I00B.

\end{document}